\documentclass[a4paper, 10pt, reqno]{amsart}
\usepackage{amsmath,amssymb,amsthm,mathtools}
\usepackage{enumitem,microtype}
\usepackage{xcolor,etoolbox}
\numberwithin{equation}{section}
\makeatletter
\patchcmd{\subsection}{\normalfont\bfseries}
 {\normalfont\bfseries\color{black}}{}
 {\PackageError{heading-color}{Cannot color subsection headings}{Check the amsart subsection definition.}}
\makeatother
\usepackage[hidelinks]{hyperref}

\newtheorem{theorem}{Theorem}[section]
\newtheorem{proposition}[theorem]{Proposition}
\newtheorem{lemma}[theorem]{Lemma}
\newtheorem{corollary}[theorem]{Corollary}
\theoremstyle{definition}
\newtheorem{definition}[theorem]{Definition}

 \DeclareMathOperator{\ord}{ord}

 \DeclareMathOperator{\supp}{supp}

\DeclareMathOperator{\Aut}{Aut}

\newcommand{\red}{\text{\rm red}}
\newcommand{\A}{\mathcal A}
\newcommand{\B}{\mathcal B}
\newcommand{\F}{\mathcal F}
\newcommand{\Z}{\mathbb Z}
\newcommand{\N}{\mathbb N}

\newcommand{\Ftwo}{\mathbb F_2}
\newcommand{\Lset}{\mathsf L}

\numberwithin{equation}{section}

\newif\ifshowmergerevisions
\showmergerevisionstrue

\begin{document}

\title{On the arithmetic of Krull monoids with small class groups}

\author{Alfred Geroldinger and Cong Lin and Wenkai Yang }
\address{Department of Mathematics and Scientific Computing\\ University of Graz, NAWI Graz\\ Heinrichstra{\ss}e 36\\ 8010 Graz, Austria, \url{https://geroldinger.github.io}}
\email{alfred.geroldinger@uni-graz.at}

\address{Center for Combinatorics \\ Nankai University, Tianjin 300071, P.R. China}
\email{9820260111@nankai.edu.cn}

\address{Center for Combinatorics \\ Nankai University, Tianjin 300071, P.R. China}
\email{9820250116@nankai.edu.cn}



\begin{abstract}
Let $H$ be a Krull monoid (e.g., a Krull domain) with finite class group and suppose that each class contains a prime divisor. There is a characterization (in terms of class groups) when all length sets are arithmetic progressions, with gaps allowed at the initial and end part of  length sets. The only class group in this characterization for which the set of successive distances in length sets is unknown is the group $C_4 \oplus C_4 \oplus C_4$. The present paper closes this gap and, furthermore, studies additional aspects of the arithmetic of Krull monoids with class group $C_4 \oplus C_4 \oplus C_4$. Our progress is based on the characterization of all minimal zero-sum sequences of maximal length over the group $C_4 \oplus C_4 \oplus C_4$.
Such characterizations for groups of rank greater than two are known just for a small number of groups.
\end{abstract}

\maketitle

\section{Introduction}\label{1}

Let $H$ be a Krull monoid or a Krull domain with finite class group $G$ and suppose that each class contains a prime divisor.  Every nonunit $a \in H$ has a factorization into irreducibles, and its  length set is $\mathsf L (a) = \{ k \colon a \ \text{is a product of $k$ irreducibles} \}$. The monoid is factorial if and only if the class group is trivial. In the non-factorial case, the system $\mathcal L (H) = \{ \mathsf L (a) \colon a \in H \}$ is a key parameter describing the non-uniqueness of factorizations. All length sets are finite, and it is classical that they are all singletons if and only if $|G| \le 2$. In case $|G| \ge 3$, there is an (abstract) Structure Theorem saying that length sets are almost arithmetic multiprogressions with global bounds for all involved parameters, and this description is best possible (\cite{Sc09a}). However, precise values (in terms of $H$ or $G$) for the parameters are not known in general. 

More is known for a small number of groups. The following conditions are equivalent (we recall \cite[Corollary 8.2.21]{Ge-Gr-Zh26a} in informal terms; a more precise formulation appears in Subsection \ref{sec:2.2}).

\begin{enumerate}
\item[(a)] Every length set $L \in \mathcal L (H)$ is an arithmetic progression, with gaps allowed in a globally bounded initial and end part of $L$.

\item[(b)] $G$ is isomorphic to a subgroup of $C_3^3$ or $C_4^3$.
\end{enumerate}
The set of distances $\Delta (H)$ is a key parameter controlling the structure of length sets. It consists of all successive distances occurring in length sets of $H$. The set of distances is known for all groups in Condition (b), apart from $C_4^3$. In the current paper we close this gap and study further aspects  of the arithmetic of Krull monoids with class group $C_4^3$ and prime divisors in all classes. A main result is Theorem \ref{transfer-main}. To mention a few key examples covered by our results, we recall that 
Dedekind domains are Krull, and rings of integers in algebraic number fields have finite class group and infinitely many prime ideals in each class. Thousands  of algebraic number fields with class group being isomorphic to $C_4 \oplus C_4 \oplus C_4$ can be found on the website \cite{lmfdb}. More examples are discussed in Section \ref{sec:arithmetic}.

It is well-known that the system $\mathcal L (H)$ coincides with the system $\mathcal L \big( \mathcal B (G) \big)$, where $\mathcal B (G)$ is the monoid of zero-sum sequences over the class group $G$. The irreducible elements of $\mathcal B (G)$ are the minimal zero-sum sequences over $G$, and they are studied with methods from additive combinatorics. The Davenport constant $\mathsf D (G)$ is the maximal length of a minimal zero-sum sequence. The precise value of $\mathsf D (G)$ is known for $p$-groups, groups of rank at most two, and others. But, it is open in general, even for groups of rank three. Even less is known about the structure of minimal zero-sum sequences of length $\mathsf D (G)$. It is trivial for cyclic groups, known for groups of rank two (\cite[Theorem 4.5.2]{Ge-Gr-Zh26a}; the proof spans more than 100 pages), and for a couple of very special series of groups (e.g., \cite{Sc11b, Sa-Ch14a}). Aside from being of interest in its own right, a good understanding of the structure of minimal zero-sum sequences over $G$ is of crucial importance for various arithmetic problems in $\mathcal B (G)$.

In Section \ref{sec:new-lemmas}, we characterize minimal zero-sum sequences of maximal length over the group $C_4^3$ (Theorem \ref{thm:main}).
In Section \ref{sec:catenary}, we determine the precise value of  the catenary degree and of the maximum of the set of distances (Theorem \ref{thm:catenary}).
 In Section \ref{sec:max-elasticity}, we study the structure of length sets with maximal elasticity. We refer to Subsection \ref{sec:2.2} for a discussion on how all these results are connected.
Finally, in Section~\ref{sec:arithmetic} we prove, among others,  that $\Delta(H)=[1,5]$ for every transfer Krull monoid $H$ over $C_4^3$, a setting that includes all Krull monoids with class group $C_4^3$ and prime divisors in all classes.  Section \ref{sec:notation-main} begins by establishing the necessary background from factorization theory and zero-sum theory.

\smallskip
\section{Background on factorization theory and zero-sum theory}\label{sec:notation-main}
\smallskip

We denote by $\mathbb N$ the set of positive integers and by $\mathbb P \subseteq \mathbb N$ the set of prime numbers. For $p \in \mathbb P$, let $\mathbb F_p$ be the field with $p$ elements. Whenever convenient, we use the vector space structure of elementary $p$-groups over $\mathbb F_p$. For real numbers $a, b \in \mathbb R$, let $[a,b] = \{ x \in \Z \colon a \le x \le b\}$ be the discrete interval between $a$ and $b$. Let $L = \{m_0, \ldots, m_k\} \subseteq \N_0$ be a finite nonempty subset with $m_0<\ldots<m_k$. Then  $\Delta (L) = \{m_i - m_{i-1} \colon i \in [1,k] \} \subseteq \N$ is the {\it set of distances} of $L$ and, if $m_0 > 0$, $\rho (L) = m_k/m_0$ is the {\it elasticity} of $L$. For convenience, we set $\rho ( \{0\})=1$.

Let $S$ be a commutative semigroup with identity. Then $S^{\times}$ is its group of invertible elements and $S_{\red} = \{ a S^{\times} \colon a \in S\}$ is the associated reduced monoid. An element $a \in S$ is said to be
\begin{itemize}
\item {\it cancellative} if $ab=ac$ implies $b=c$ for all $b,c\in S$.

\item {\it unit-cancellative} if $a=au$ implies $u\in S^{\times}$ for every $u\in S$.
\end{itemize}
Then $S$ is called {\it cancellative} resp. {\it unit-cancellative} if every element of $S$ is cancellative resp. unit-cancellative. By a {\it monoid}, we mean a unit-cancellative commutative semigroup with identity. For a set $P$, let $\mathcal F(P)$ denote the free abelian monoid with basis $P$, in multiplicative notation. If 
\[
a = \prod_{p \in P} p^{\mathsf v_p (a)} \in \mathcal F (P) \,, 
\]
where $\mathsf v_p \colon \mathcal F (P) \to \N_0$ is the $p$-adic exponent, then $|a| = \sum_{p \in P} \mathsf v_p (a) \in \N_0$ is the {\it length} of $a$ and $\supp (a) = \{p \in P \colon \mathsf v_p (a)>0\} \subseteq P$ is the {\it support} of $a$.

\subsection{Monoids and Factorizations} \label{sec:2.1}
We gather basic concepts from factorization theory (for details and proofs we refer to \cite{Ge-HK06a, Ge-Gr-Zh26a}). All definitions are stated in the monoid setting but apply to commutative integral domains in the obvious way. 
Let $H$ be a monoid. Then $\mathcal A (H) \subseteq H$ is the set of {\it atoms} ({\it irreducible elements})  of $H$,
$\mathsf Z (H) := \mathcal F \big( \mathcal A (H_{\red}) \big)$ is the {\it factorization monoid} of $H$, and $\pi_H = \pi \colon \mathsf Z (H) \to H_{\red}$ is the factorization homomorphism. Then every nonunit of $H$ is a product of atoms if and only if $\pi$ is surjective, and if this holds, then $H$ is called atomic. For an element $a \in H$,
\begin{itemize}
\item $\mathsf Z_H (a) = \mathsf Z (a) = \pi^{-1} (aH^{\times})$ is the {\it set of factorizations} of $a$, and 

\item $\mathsf L_H (a) = \mathsf L (a) = \{ |z| \colon z \in \mathsf Z (a) \} \subseteq \N_0$ is the {\it length set} of $a$.
\end{itemize}
Thus, in informal terms, factorizations of $a$ are formal products of atoms whose product in $H_{\red}$ is $aH^\times$. Furthermore, we have $0 \in \mathsf L (a)$ if and only if $a \in H^{\times}$ and $1 \in \mathsf L (a)$ if and only if $a \in \mathcal A (H)$. Then
\[
\mathcal L (H) = \{\mathsf L (a) \colon a \in H \}
\]
is the {\it system of length sets} of $H$. In order to simplify some forthcoming definitions, we suppose now that $H$ is atomic (equivalently, all length sets are nonempty) and that all length sets are finite (this holds true if $H$ satisfies the ACC on divisorial ideals whence, in particular, for all Krull monoids and  for all noetherian domains). The monoid $H$ is called {\it half-factorial} if $|L|=1$ for all $L \in \mathcal L (H)$. If $H$ is not half-factorial, then there are arbitrarily large length sets. The set
\[
\Delta (H) = \bigcup_{L \in \mathcal L (H)} \Delta (L) \ \subseteq \ \N
\]
is the {\it set of distances} of $H$.
Thus, $\Delta (H) = \emptyset$ if and only if $H$ is half-factorial, and otherwise we have $\min \Delta (H) = \gcd \Delta (H)$.
If $H$ is not half-factorial and $d\in\mathbb N$, then $\Delta(H)=\{d\}$ if and only if every length set is an arithmetic progression with difference $d$.

A finite nonempty set $L\subset\mathbb Z$ is an \emph{almost arithmetical
progression} (AAP) with difference $d\in\mathbb N$, length $\ell\in\mathbb N_0$,
and bound $M\in\mathbb N_0$ if
\[
 L=y+(L'\cup\{jd:j\in[0,\ell]\}\cup L'')\subseteq y+d\mathbb Z,
\]
where $y\in\mathbb Z$, $L'\subseteq[-M,-1]$, and $L''\subseteq\ell d+[1,M]$.

\subsection{Krull Monoids and Krull Domains} \label{sec:2.2}
We gather some basics on Krull monoids (for details and proofs see \cite{HK98, Ge-HK06a, HK25a}). 
The monoid $H$ is a {\it Krull monoid} if it is cancellative and satisfies one of the following equivalent conditions.
\begin{itemize}
\item[(a)] $H$ satisfies the ACC on divisorial ideals and is completely integrally closed.
\item[(b)] $H$ has a divisor theory.
\item[(c)] There is a free abelian monoid $D$ such that $H_{\red} \hookrightarrow D$ is a divisor homomorphism.
\end{itemize}
If $\varphi \colon H \to D = \mathcal F (P)$ is a divisor theory, then
\[
\mathcal C (H) = \mathsf q (D)/ \mathsf q ( \varphi (H) )
\]
is the {\it class group} of $H$.  For $a \in \mathsf q (D)$, we denote by $[a]= a \mathsf q ( \varphi (H))$ the class containing $a$, and
\[
G_0 = \{ [p] \colon p \in P\} \subseteq \mathcal C (H)
\]
is the {\it set of classes containing prime divisors}. Let $D$ be a commutative integral domain. Then 
$D$ is a Krull domain if and only if its monoid of nonzero elements $D \setminus \{0\}$ is a Krull monoid if and only if its monoid $\mathcal I^* (D)$ of invertible ideals is  a Krull monoid, and the class group of $D\setminus\{0\}$ coincides with the usual class group of $D$. The arithmetic of Krull monoids is a topic that has been studied extensively, both in the case of finite class groups and in the case of infinite class groups (see the monographs \cite{Ge-HK06a, Gr22a}, or \cite{Co25a, Ch26a, Ki28a} for some recent progress).

We now state the characterization, mentioned in  the Introduction, more precisely. For a Krull monoid $H$ with class group $G$ and prime divisors in each class, the following two conditions are equivalent (\cite[Corollary 8.2.21]{Ge-Gr-Zh26a}).
\begin{enumerate}
\item[(a)] There is a bound $M \ge 0$ such that all $L \in \mathcal L (H)$ are AAPs with bound $M$.

\item[(b)] $G$ is isomorphic to a subgroup of $C_3^3$ or $C_4^3$.
\end{enumerate}
Suppose that $G=C_4^3$. Then these conditions hold, and it is known that  the occurring differences $d$ of these AAPs are either $1$ or $2$. Every length set of maximal elasticity is an AAP with difference $1$ and a bound depending only on $G$ (see Lemmas~\ref{5.1} and~\ref{5.2}).  Theorem \ref{transfer-main} shows that the set of distances equals $[1,5]$, whence the distances larger than $2$ occur in the initial and end parts (which are bounded by $M$) of the length sets. 
The general result above offers no information on the bound $M$. At least in the case of length sets with maximal elasticity, Theorem \ref{5.6} seems to indicate that this bound is extremely small. 

\subsection{Zero-Sum Sequences over abelian groups}
Let $G$ be an additive, finite abelian group and let $G_0$ be a nonempty subset of $G$.  The elements of the (multiplicative) free abelian monoid $\mathcal F (G_0)$ are called {\it sequences} over $G_0$, and the trivial sequence is the sequence with no terms. If
\[
S = g_1 \cdot \ldots \cdot g_{\ell} = \prod_{g \in G_0} g^{\mathsf v_g (S)} \in \mathcal F (G_0)
\]
is a sequence over $G_0$, then $\mathsf v_g(S)$ is the \emph{multiplicity} of $g$ in $S$,
$|S|=\ell=\sum_{g\in G}\mathsf v_g(S)$ is the \emph{length} of $S$, and
 $\supp(S)=\{g\in G:\mathsf v_g(S)>0\}$ is the \emph{support} of $S$. Moreover, 
\begin{itemize}[leftmargin=6mm,labelsep=1.5mm,itemsep=1pt,parsep=0pt,topsep=3pt]
\item $\sigma(S)=\sum_{i=1}^{\ell}g_i=\sum_{g\in G}\mathsf v_g(S)g$ is the \emph{sum} of $S$,

\item $\mathsf k (S) = \sum_{i=1}^{\ell} 1 /\ord (g_i)$ is  the {\it cross number} of $S$,

\item $S_{G_1}=\prod_{g\in G_1}g^{\mathsf v_g(S)}$ is the subsequence of $S$ consisting of the terms in $G_1$, for $G_1\subseteq G$, 

\item $\mathsf h(S)=\max \{ \mathsf v_g(S) \colon g \in G_0\}$ is the \emph{maximum multiplicity} of $S$, 

\item $\Sigma (S) = \{\sum_{i \in I} g_i \colon \emptyset \ne I \subseteq [1, \ell]\}$ is the set of subsequence sums, and

\item $\Sigma^*(S)= \Sigma (S) \cup \{0\}$.
\end{itemize}
If $\varphi \colon G_0 \to G_1$ is a map, then $\varphi (S) = \varphi (g_1) \cdot \ldots \cdot \varphi (g_{\ell})$ and $-S = (-g_1)\cdot \ldots \cdot (-g_\ell)$. The sequence $S$ is called
\begin{itemize}
\item {\it trivial} if $S = 1_{\mathcal F (G_0)}$,

\item {\it squarefree} if $\mathsf v_g (S) \le 1$ for all $g \in G_0$, and

\item  {\it zero-sum free} if $0 \notin \Sigma (S)$.
\end{itemize}
Then
\[
\mathcal B (G_0) =  \{ S \in \mathcal F (G_0) \colon \sigma (S)=0 \} \subseteq \mathcal F (G_0)
\]
is a submonoid, called the {\it monoid of zero-sum sequences} over $G_0$. The atoms of $\mathcal B (G_0)$ are the {\it minimal zero-sum sequences} over $G_0$. Since $\mathcal B (G_0)$ satisfies Condition (c) of Subsection \ref{sec:2.2}, it is a Krull monoid. If $|G| \ge 3$, then the inclusion $\mathcal B (G) \hookrightarrow \mathcal F (G)$ is a divisor theory, the class group of $\mathcal B (G)$ is isomorphic to $G$, and each class contains precisely one prime divisor. Its relevance for the arithmetic of general Krull monoids will be discussed in Section \ref{sec:arithmetic}. For simplicity of notation, we follow the usual convention and
set $* (G_0) := * \big( \mathcal B (G_0) \big)$ for all arithmetic invariants; in particular, $\mathcal A(G_0):=\mathcal A(\mathcal B(G_0))$,  $\mathcal L (G_0) := \mathcal L \big( \mathcal B (G_0) \big)$, $\Delta (G_0) := \Delta \big(\mathcal B (G_0) \big)$, and so on. Furthermore, we set
\begin{itemize}
\item $\mathcal A^* (G_0) = \{ S\in \mathcal F (G_0) \colon S \text{ is zero-sum free} \}$,

\item $\mathsf k (G_0) = \max \{ \mathsf k (S) \colon S\in \mathcal A^* (G_0) \}$,

\item $\mathsf d (G_0) = \max \{ |S| \colon S\in \mathcal A^* (G_0) \}$,

\item $\mathsf D (G_0) = \max \{ |S| \colon S \in \mathcal A (G_0) \}$, and

\item $\mathcal A_{\max} (G_0) = \{ S \in \mathcal A (G_0) \colon |S| = \mathsf D (G_0) \}$.
\end{itemize}
Then $\mathsf d (G_0)$ resp. $\mathsf D (G_0)$ are the small resp. the large {\it Davenport constant} of $G_0$, and $\mathsf d (G)+1 = \mathsf D (G)  \le |G|$.

\smallskip
\section{A characterization of minimal zero-sum sequences of maximal length over \texorpdfstring{$C_4^3$}{C4 cubed}}\label{sec:new-lemmas}
\smallskip

Theorem~\ref{thm:main} characterizes the minimal zero-sum sequences of maximal length over $C_4^3$.
Let $G = C_{n_1} \oplus \ldots \oplus C_{n_r}$ with $1 < n_1 \mid \ldots \mid n_r$. Then a canonical example  shows that
\begin{equation} \label{basic-Davenport}
\mathsf D^* (G) := 1 + \sum_{i=1}^r (n_i-1) \le \mathsf D (G) \,.
\end{equation}
The inequality can be strict (for recent progress on upper bounds we refer to \cite{Wa28a}), but equality holds for $p$-groups and for groups of rank at most two. It is open whether equality holds for all groups of rank $r=3$. If $G$ is cyclic, every minimal zero-sum sequence $S$ of maximal length has the form $S=g^{|G|}$ for a generator $g$ of $G$. A full characterization is known for groups of rank two, but beyond that such characterizations are known only in a few cases. Widely studied problems ask for the order of elements and for the multiplicity of elements in minimal zero-sum sequences. But even when it comes to these questions, the level of knowledge is very limited (for progress with respect to the multiplicity see \cite{O-P-S-S11}).

The following lemma records the values of the Davenport constant and the cross number used below.

\begin{lemma}\label{lem:p-group}
Let $G = C_{n_1} \oplus \ldots \oplus C_{n_r}$ with $1 < n_1 \mid \ldots \mid n_r$. 
\begin{enumerate}
\item If $G$ is a $p$-group or $r \le 2$, then  $\mathsf D(G)=1+\sum_{i=1}^r({n_i}-1)$.

\item If $G$ is a $p$-group, then $\mathsf k(G)= \sum_{i=1}^r \frac{n_i-1}{n_i}$.

\item If $G$ is a $p$-group with $n_1= \ldots = n_r$ and $U\in\A_{\max}(G)$, then $\ord(g)=n_r$ for every $g\in\supp(U)$.
\end{enumerate}
\end{lemma}

\begin{proof}
Parts~1 and~2 follow from \cite[Theorems~5.5.9 and~5.8.3]{Ge-HK06a} and $\mathsf D(G)=\mathsf d(G)+1$.

3. See \cite[Corollary~3.6]{Ge-Ya27a}.
\end{proof}

For later convenience, we summarize the consequences of Lemma \ref{lem:p-group} for $C_4^3$ and its subgroups.

\begin{corollary}\label{cor:numerical-constants}
Let $G=C_4^3$. Then $\mathsf D(G)=10$ and $\mathsf k(G)=9/4$. Moreover,
$\mathsf D(C_2^3)=4$, and $\mathsf D(H)\le8$ for every proper subgroup $H<G$.
\end{corollary}

\begin{proof}
The assertions for $C_4^3$ and $C_2^3$ follow from Parts~1 and~2 of Lemma~\ref{lem:p-group}.
Every proper subgroup $H$ of $C_4^3$ is contained in a subgroup of index two which  is isomorphic to $C_2\oplus C_4^2$. By Part~1 we have $\mathsf D(H)\le \mathsf D(C_2\oplus C_4^2)=8$. 
\end{proof}

Proofs of the following two lemmas can be found in \cite[Proposition~4.2.15 and Theorem~4.6.2]{Ge-Gr-Zh26a}.

\begin{lemma}\label{lem:rank-two}
Let $G=C_4^2$. A sequence $S\in\F(G)$ is a minimal zero-sum sequence
of length $\mathsf D(G)=7$ if and only if there is a basis $(e_1,e_2)$
of $G$ such that
\[
S=e_1^3\prod_{i=1}^4(e_2+x_i e_1),
\]
where $x_i\in[0,3]$ for $i\in[1,4]$ and
$\sum_{i=1}^4x_i\equiv1\mod4$.
\end{lemma}

\begin{lemma}\label{prop:rank-three-high-multiplicity}
Let  $G=C_n^3$ with $n \ge 2$ and let $U\in\A(G)$ with $|U|=3n-2$.
If $e_1\in G$ satisfies $\mathsf v_{e_1}(U)\ge n-1$, then there is a basis
$(e_1,e_2,e_3)$ of $G$ such that
\[
 U=e_1^{n-1}\prod_{i=1}^{n-1}(a_i e_1+e_2)
 \prod_{j=1}^{n}(b_j e_1+c_j e_2+e_3),
\]
where $a_i\in[0,n-1]$ for $i\in[1,n-1]$, $b_j,c_j\in[0,n-1]$ for $j\in[1,n]$, and
$\sum_{i=1}^{n-1}a_i+\sum_{j=1}^n b_j
\equiv\sum_{j=1}^n c_j\equiv1 \mod n$.
\end{lemma}

\begin{theorem}\label{thm:main}
Let $G=C_4^3$ and let $U\in\F(G)$.
Then $U$ is a minimal zero-sum sequence of length $10$
if and only if there is a basis $(e_1,e_2,e_3)$ of $G$
such that $U$ has one of the following five forms.
\begin{enumerate}[label=\textnormal{(\roman*)},ref=\roman*,leftmargin=8mm]
\item\label{item:main-standard}
\[
U=(e_3+s_1)(e_3+s_2)(e_3+s_3)(e_3+s_4)g^{-1}S, \quad \text{where}
\]
$S=e_1^3\prod_{i=1}^4(e_2+x_i e_1)$,
$x_1,\ldots,x_4\in[0,3]$, $\sum_{i=1}^4x_i\equiv1\mod 4$,
$g\mid S$, and $s_1,\ldots,s_4\in \langle e_1, e_2 \rangle$ satisfy
$s_1+\ldots+s_4=g$, with $S$ as in Lemma~\ref{lem:rank-two}.

\item\label{item:main-ii}
\[
U=e_1^2e_2^2e_3^2(e_1+2e_2)(e_1-e_2+2e_3)
(-e_1+2e_2+e_3)(e_1-e_2-e_3).
\]

\item\label{item:main-iii}
\[
U=e_1^2e_2^2e_3^2(e_1+2e_2+2e_3)(e_1-e_2)
(e_1+2e_2-e_3)(-e_1-e_2+e_3).
\]

\item\label{item:main-iv}
\[
U=e_1^2e_2^2e_3(e_3+2e_1)(e_3+2e_2)
(-e_1+e_3)(-e_2+e_3)(e_1+e_2-e_3).
\]

\item\label{item:main-v}
\[
U=e_1^2e_2^2e_3(e_3+2e_2)(e_1+2e_2+2e_3)(e_1-e_3)
(-e_1-e_2+2e_3)(e_1-e_2-e_3).
\]
\end{enumerate}
The five forms are pairwise disjoint and each is preserved by automorphisms of $G$.
Form \textnormal{(\ref{item:main-standard})} contains more than one orbit under $\Aut(G)$, and each of forms \textnormal{(\ref{item:main-ii})--(\ref{item:main-v})} is a single orbit.
\end{theorem}

We call a sequence \emph{standard} if it has form \textnormal{(\ref{item:main-standard})} with respect to some basis of $G$, and \emph{nonstandard} otherwise.

\smallskip
For the rest of this section, let $G=C_4^3$, let $\phi:G\to G/2G$ be the canonical epimorphism, and let $\varphi:G/2G\to2G$ be the isomorphism defined by $\varphi(\phi(g))=2g$ for $g\in G$. Both $G/2G$ and $2G$ are $\mathbb F_2$-vector spaces, with $\mathbb F_2 = \{0,1\}$.

Let $k \in [1,3]$ and let $g_1, \ldots, g_k \in G$ be such that $\phi(g_1),\ldots,\phi(g_k)$ are linearly independent. We assert that $g_1,\ldots,g_k$ can be extended to a basis of $G$.
Indeed, since $\phi$ is surjective, there exist $g_{k+1},\ldots,g_3\in G$ such that $(\phi(g_1),\phi(g_2),\phi(g_3))$ is a basis of $G/2G$.
The matrix with columns $g_1,g_2,g_3$ in a fixed basis of $G$ has odd determinant, whence its determinant is a unit modulo $4$ and
$(g_1,g_2,g_3)$ is a basis of $G$.

\begin{lemma}\label{lem:certificate}
Let $U\in\A_{\max}(G)$. The following statements are equivalent.
\begin{enumerate}[label=\textnormal{(\alph*)},leftmargin=8mm]
\item The sequence $U$ is standard.
\item There is an epimorphism $\chi:G\to \Z/4\Z$ such that $\chi(U)=0^6 (1+4\Z)^4$.
\end{enumerate}
\end{lemma}

\begin{proof}
Suppose that $U$ has form \textnormal{(\ref{item:main-standard})} with respect to a basis $(e_1,e_2,e_3)$ of $G$.
The homomorphism $\chi:G\to \Z/4\Z$ defined by $\chi(e_1)=\chi(e_2)=0$ and $\chi(e_3)=1+4\Z$ satisfies $\chi(U)=0^6(1+4\Z)^4$. 

Conversely, suppose that $\chi(U)=0^6 (1+4\Z)^4$ and let $H=\ker\chi$.
Let $e\in G$ satisfy $\chi(e)=(1+4\Z)$. Then $\ord(e)=4$ and
$\langle e\rangle\cap H=\{0\}$. Since $[G:H]=4$, we have
$G=\langle e\rangle\oplus H$ and hence $H\cong C_4^2$.
Let $W=U_H$ and $V=UW^{-1}$. Then $|W|=6$, $\chi(V)=(1+4\Z)^4$, and
$V=(e+s_1) \cdot \ldots \cdot (e+s_4)$ with $s_1,\ldots,s_4\in H$.
Let $g=\sigma(V)$ and $S=gW$. Since $4e=0$, we have
$g=s_1+\ldots+s_4\in H$ and $\sigma(S)=\sigma(U)=0$.

To prove $S\in\A(H)$, let $1\ne T\mid S$ with $\sigma(T)=0$.
Since $W$ is a proper subsequence of $U\in\A(G)$, we have
$T\nmid W$. Thus $T=gT'$ with $T'\mid W$. Now
$\sigma(VT')=\sigma(gT')=0$, so $VT'=U$ and $T'=W$.
Hence $T=S$ and $S\in\A(H)$. By Lemma~\ref{lem:p-group},
$|S|=7=\mathsf D(H)$. By Lemma~\ref{lem:rank-two}, there is a basis $(e_1,e_2)$ of $H$ for which $S$ has the form in \textnormal{(\ref{item:main-standard})}. With $e_3=e$, the sequence $U=Vg^{-1}S$ has that form.
\end{proof}

\subsection{Reduction modulo \texorpdfstring{$2G$}{2G}}

\begin{lemma}\label{lem:order-four}
Let $U\in\A_{\max}(G)$. Then $\ord(g)=4$ for every $g\in \supp ( U)$.
In particular, $\mathsf h(U)\le3$.
Moreover, $|\{g\in G:\mathsf v_g(U)\ge2\}|\le3$.
\end{lemma}

\begin{proof}
By Part~3 of Lemma~\ref{lem:p-group}, we have $\ord(g)=4$ for every $g\in\supp(U)$.
If $\mathsf v_g(U)\ge4$, then $g^4$ is a zero-sum subsequence of length $4<10=|U|$, a contradiction. It follows
that $\mathsf h(U)\le3$.

Suppose that that $U$ contains four distinct elements $g_1,g_2,g_3,g_4$ with $\mathsf v_{g_i}(U)\ge2$ for $i\in[1,4]$. The elements
$2g_1,2g_2,2g_3,2g_4$ are linearly dependent in $2G$, whence
$\sum_{i\in J}2g_i=0$ for some nonempty $J\subseteq[1,4]$.
Then $\prod_{i\in J}g_i^2$ is a proper zero-sum subsequence of $U$, a contradiction.
\end{proof}

\begin{lemma}\label{lem:three-pairs}
Let $U\in\A_{\max}(G)$. Then
\[
 \sum_{c\in(G/2G)\setminus\{0\}}
 \left\lfloor\frac{\mathsf v_c(\phi(U))}{2}\right\rfloor=3.
\]
If $U=(\prod_{i=1}^3x_i y_i)T$ with $\phi(x_i)=\phi(y_i)$ for $i\in[1,3]$,
then $|\supp(\phi(T))|=4$, $\sigma(\phi(T))=0$, and
$\langle\supp(\phi(T))\rangle=G/2G$.
\end{lemma}
\begin{proof}
Let $k=\sum_{0\ne c\in G/2G}\lfloor\mathsf v_c(\phi(U))/2\rfloor$.
If $k\ge4$, then there are four disjoint pairs $x_i y_i$ of $U$ with
$\phi(x_i)=\phi(y_i)$ for $i\in[1,4]$. Thus $x_i+y_i\in2G\setminus\{0\}$,
since otherwise $x_i y_i$ would be a zero-sum subsequence of $U$
of length $2<|U|$.
By Corollary~\ref{cor:numerical-constants}, $\mathsf D(2G)=4$, so
$\sum_{i\in J}(x_i+y_i)=0$ for some nonempty $J\subseteq[1,4]$.
The sequence $\prod_{i\in J}(x_i y_i)\mid U$ satisfies
$\sigma(\prod_{i\in J}(x_i y_i))=0$ and
$|\prod_{i\in J}(x_i y_i)|=2|J|\in[2,8]$, a
contradiction  to $U\in\A(G)$ and $|U|=10$.
Thus $k\le3$.

For the lower bound on $k$, note that every element of $\supp(U)$ has order four by Lemma~\ref{lem:order-four}. Hence
$0\notin\supp(\phi(U))$, since every element of $2G$ has order at most two.
Since $|U|=10$, we have
$|\{0\ne c\in G/2G:\mathsf v_c(\phi(U))\text{ is odd}\}|=10-2k\le7$.
Hence $k\ge2$. If $k=2$, exactly six nonzero elements of $G/2G$ have odd
multiplicity in $\phi(U)$. Let $c_0$ be the unique nonzero element for which
$\mathsf v_{c_0}(\phi(U))$ is even.
Since $\sum_{c\in G/2G}c=0$, we obtain
$\phi(\sigma(U))=\sum_{c\in(G/2G)\setminus\{0,c_0\}}c=c_0\ne0$,
a contradiction.
Hence $k=3$.

For $\prod_{i=1}^3(x_i y_i)\mid U$ with $\phi(x_i)=\phi(y_i)$, let
$T=U\prod_{i=1}^3(x_i y_i)^{-1}$.
Then $|\phi(T)|=|\supp(\phi(T))|=4$, since $\mathsf v_c(\phi(T))\ge2$
for any $c\in G/2G$ would provide a fourth pair.
Also $\sigma(\phi(T))=\phi(\sigma(U))=0$,
because $\phi(x_i)+\phi(y_i)=0$ for $i\in[1,3]$.
Since $0\notin\supp(\phi(T))$ and every proper subgroup of $G/2G$
has at most three nonzero elements, $\langle\supp(\phi(T))\rangle=G/2G$.
\end{proof}

\begin{lemma}\label{lem:two-bases}
Let $U\in\A_{\max}(G)$ and
suppose that $\prod_{i=1}^3(x_i y_i)\mid U$ with
$\phi(x_i)=\phi(y_i)=c_i$ for $i\in[1,3]$.
For each $i$, let $c_i'\in G/2G$ satisfy $\varphi(c_i')=x_i+y_i$.
Both $(c_1',c_2',c_3')$ and $(c_1,c_2,c_3)$ are bases of $G/2G$.
Moreover, $x_i=y_i$ for at least one $i\in[1,3]$.
\end{lemma}

\begin{proof}
We first prove that $c_1',c_2',c_3'$ are linearly independent.
Assume to the contrary that  $\sum_{i\in J}c_i'=0$ for some  $\emptyset \ne J\subseteq[1,3]$. Then
$\sigma(\prod_{i\in J}x_i y_i)=\varphi(\sum_{i\in J}c_i')=0$
and $|\prod_{i\in J}x_i y_i|=2|J|\in[2,6]$, a contradiction to
 $U\in\A(G)$.

(i) Next, we show that, for any $0\ne n=(n_1,n_2,n_3)\in\Ftwo^3$,  the three elements
$c_i'+n_ic_i$ are linearly dependent. Let $V=U\prod_{i=1}^3(x_i y_i)^{-1}$.
By Lemma~\ref{lem:three-pairs}, $\supp(\phi(V))$ spans $G/2G$,
so $\Sigma^*(\phi(V))=G/2G$. Hence there exists $T\mid V$ such that
$\phi(\sigma(T))=\sum_{i=1}^3n_ic_i$. For $J\subseteq[1,3]$, let
\[
 T_J=T\prod_{\substack{i\in J\\n_i=0}}(x_i y_i)
       \prod_{\substack{i\notin J\\n_i=1}}x_i
       \prod_{\substack{i\in J\\n_i=1}}y_i .
\]
Then $\sigma(T_{\emptyset})\in2G$. Adding $i$ to $J$ changes
$\sigma(T_J)$ by $x_i+y_i=\varphi(c_i')$ if $n_i=0$, and by
$y_i-x_i=\varphi(c_i'+c_i)$ if $n_i=1$, since $2x_i=\varphi(c_i)$.
Thus $\sigma(T_J)=\sigma(T_{\emptyset})+\varphi(\sum_{i\in J}(c_i'+n_i c_i))$.
If the three elements $c_i'+n_ic_i$ were independent, then
$\{\sigma(T_J):J\subseteq[1,3]\}=2G$. Since $n_i=1$ for some $i$,
each $T_J\mid U$ contains exactly one of the two terms of that pair.
Hence $1\le|T_J|<|U|$ for every $J$, a contradiction to $U\in\A(G)$.
Consequently, 
\begin{equation}\label{eq:determinant}
\det(c_1'+n_1c_1,
c_2'+n_2c_2,
c_3'+n_3c_3)=0
\quad\text{for every }n\in\Ftwo^3\setminus\{0\}.
\end{equation}

(ii) To prove that $(c_1,c_2,c_3)$ is a basis, we compute
$\det(c_1,c_2,c_3)$ over $\Ftwo$ in the basis $(c_1',c_2',c_3')$.
Since $\sum_{n_i\in\Ftwo}(c_i'+n_i c_i)=c_i$ for each $i\in[1,3]$,
it follows by multilinearity that
\[
\det(c_1,c_2,c_3)
=\sum_{n\in\Ftwo^3}
\det(c_1'+n_1c_1,c_2'+n_2c_2,c_3'+n_3c_3) = 1 \in \mathbb F_2 ,
\]
by \eqref{eq:determinant} and $\det(c_1',c_2',c_3') = 1 \in \mathbb F_2 $.
Thus $(c_1,c_2,c_3)$ is a basis.

(iii) We assert that $x_i=y_i$ for some $i\in[1,3]$. Let
$c_i=\sum_{j=1}^3m_{ji}c_j'$ and $M=(m_{ji})$.
For $n_i=1$ and $n_j=0$ for $j\ne i$,
\eqref{eq:determinant} implies $m_{ii}=1$.
For $n_i=n_j=1$ and $n_k=0$, where $\{i,j,k\}=[1,3]$,
the same identity reduces to $m_{ij}m_{ji}=0$.
Thus $|\{(i,j)\in[1,3]^2:i\ne j,\ m_{ji}=1\}|\le3$.
If $|\{j\in[1,3]\setminus\{i\}:m_{ji}=1\}|\ge1$ for every $i\in[1,3]$,
then $|\{j\in[1,3]\setminus\{i\}:m_{ji}=1\}|=1$ for every $i\in[1,3]$.
Together with $m_{ii}=1$, this would imply
$\sum_{j=1}^3m_{ji}=0$ in $\Ftwo$ for every $i\in[1,3]$.
Thus $(1,1,1)M=(0,0,0)$ with $(1,1,1)\ne(0,0,0)$, a contradiction to
$\det M=\det(c_1,c_2,c_3)=1$. Hence there is $i\in[1,3]$ such that
$m_{ji}=0$ for every $j\ne i$, so $c_i=c_i'$. It follows that
$2x_i=\varphi(c_i)=\varphi(c_i')=x_i+y_i$, and therefore $x_i=y_i$.
\end{proof}

\begin{lemma}\label{lem:three-projections}
Let $U\in\A_{\max}(G)$. Then there is a basis $(c_1,c_2,c_3)$ of $G/2G$ such that
$\phi(U) \in \mathcal F (G/2G)$ has one of the following three forms.
\begin{align*}
\textnormal{(I)}\quad&c_1^3c_2^3c_3^3(c_1+c_2+c_3),\\
\textnormal{(II)}\quad&c_1^3c_2^3c_3^2(c_1+c_3)(c_2+c_3),\\
\textnormal{(III)}\quad&c_1^3c_2^2c_3^2(c_1+c_2)(c_1+c_3)
(c_1+c_2+c_3).
\end{align*}
\end{lemma}

\begin{proof}
To determine $\phi(U)$, let $x_i y_i$, $i\in[1,3]$, be three disjoint pairs of $U$
with $\phi(x_i)=\phi(y_i)=c_i$,
and let $T=U\prod_{i=1}^3(x_i y_i)^{-1}$.
By Lemmas~\ref{lem:three-pairs} and~\ref{lem:two-bases},
$(c_1,c_2,c_3)$ is a basis, $|\supp(\phi(T))|=4$,
$0\notin\supp(\phi(T))$, and $\sigma(\phi(T))=0$.
The set $H=(G/2G)\setminus\supp(\phi(T))$ satisfies
$|H|=4$, $0\in H$, and
$\sum_{h\in H}h=\sum_{c\in G/2G}c-\sigma(\phi(T))=0$,
so the three nonzero elements of $H$ have the form $a,b,a+b$.
Hence $H\le G/2G$ has index two.
Since $\{c_1,c_2,c_3\}\nsubseteq H$, we may relabel $c_1,c_2,c_3$ so that
$c_i\notin H$ precisely for $i\in[1,j]$, where $j\in[1,3]$.
For $I\subseteq[1,3]$, we have $\sum_{i\in I}c_i\in\supp(\phi(T))$
if and only if $|I\cap[1,j]|$ is odd.
Since $\phi(U)=c_1^2c_2^2c_3^2\phi(T)$, the three cases $j=3,2,1$ correspond to
\textnormal{(I)}, \textnormal{(II)}, and \textnormal{(III)}, respectively.
\end{proof}

\subsection{Multiplicity and nonstandard sequences}

\begin{lemma}\label{lem:h-three}
Let $U\in\A_{\max}(G)$ with $\mathsf h(U)=3$. Then $U$ is standard.
\end{lemma}

\begin{proof}
Let $e_1 \in \supp ( U)$ satisfy $\mathsf v_{e_1}(U)=3$. Since $|U|=10$,
it follows from Lemma~\ref{prop:rank-three-high-multiplicity} with $n=4$ that there is a
basis $(e_1,e_2,e_3)$ for which the homomorphism $\chi:G\to \Z/4\Z$ defined by
$\chi(e_1)=\chi(e_2)=0$ and $\chi(e_3)=1+4\Z$ satisfies
$\chi(U)=0^6(1+4\Z)^4$, and Lemma~\ref{lem:certificate} shows that $U$ is standard.
\end{proof}

\begin{lemma}\label{lem:first-two-projections}
Let  $U\in\A_{\max}(G)$.
\begin{enumerate}
\item If
$\phi(U)=c_1^3c_2^3c_3^3(c_1+c_2+c_3)$ with $(c_1,c_2,c_3)$
a basis of $G/2G$,
then $\mathsf h(U)=3$ and $U$ is standard.

\item Suppose that
$\phi(U)=c_1^3c_2^3c_3^2(c_1+c_3)(c_2+c_3)$ with $(c_1,c_2,c_3)$
a basis of $G/2G$.
If there is $g \in \supp (U)$ with
$\phi(g)\in\{c_1,c_2\}$ and $\mathsf v_g(U)\ge2$,
then $U$ is standard.
\end{enumerate}
\end{lemma}

\begin{proof}
1. We first prove $\mathsf h(U)=3$. Assume to the contrary that $\mathsf h(U)<3$.
Then for each $i\in[1,3]$ there is a pair $x_i y_i\mid U$ with
$x_i\ne y_i$ and $\phi(x_i)=\phi(y_i)=c_i$.
The three pairs are disjoint, and
$\phi(U\prod_{i=1}^3(x_i y_i)^{-1})=c_1c_2c_3(c_1+c_2+c_3)$.
By Lemma~\ref{lem:two-bases}, $x_i=y_i$ for some $i\in[1,3]$,
a contradiction. Hence $\mathsf h(U)\ge3$.
By Lemma~\ref{lem:order-four}, $\mathsf h(U)\le3$. Thus $\mathsf h(U)=3$, and
Lemma~\ref{lem:h-three} shows that $U$ is standard.

2. We reduce the proof to Part 1 by replacing two
terms of $U$. Interchanging $c_1,c_2$ if necessary, we may assume that
$\phi(g)=c_1$. Since any lift of $c_1,c_2,c_3$ forms a basis of $G$,
there is a basis $(e_1,e_2,e_3)$ with $e_1=g$,
$\phi(e_i)=c_i$ for $i\in[1,3]$, and $e_2,e_3\in \supp ( U)$. Then
$U=Rabcd$ with $R=e_1^2e_2y_2e_3y_3$, where $\phi(y_2)=c_2$, $\phi(y_3)=c_3$, and
\[
\phi(a)=c_1,\qquad
\phi(b)=c_2,\qquad
\phi(c)=c_1+c_3,\qquad
\phi(d)=c_2+c_3.
\]
In particular, $2a=2e_1$. Let
\begin{equation}\label{eq:second-projection-transformation}
c'=a+c-2e_1,\qquad d'=a+d,\qquad U'=Rabc'd'.
\end{equation}
Then
$\sigma(U')=\sigma(U)+2a-2e_1=0$ and
$\phi(U')=c_1^3c_2^3c_3^3(c_1+c_2+c_3)$.

We first prove that $U'\in\A(G)$. Assume to the contrary that $U'$ has a nontrivial proper zero-sum subsequence $T$.
In the product $U'=Rabc'd'$, distinguish the indicated terms
even when their values coincide. Since $\sigma(U'T^{-1})=0$,
we may interchange $T$ and $U'T^{-1}$ so that $T\mid Rabc'$. Thus
$T=T_0a^{n_1} b^{n_2}(c')^{n_3}$, where
$T_0\mid R$ and $n_1,n_2,n_3\in\{0,1\}$.

\begin{itemize}
\item If $n_3=0$, then $1\ne T\mid Rab$ and $Rab\mid Ud^{-1}$, a
contradiction to $U\in\A(G)$.

\item If $n_3=n_1=1$, then $a+c'=c$, since
$2a=2e_1$. Thus $1\ne T_0b^{n_2}c\mid Ud^{-1}$ and
$\sigma(T_0b^{n_2}c)=\sigma(T)=0$, a contradiction to $U\in\A(G)$.

\item Suppose that $n_3=1$ and $n_1=0$.
Since $\phi(c')=c_3$ and $\phi(b)=c_2$, the equality
$\phi(\sigma(T))=0$ implies $\mathsf v_{e_1}(T_0)\in\{0,2\}$.
Let $T_0'=T_0e_1^{-2}$ if $e_1^2\mid T_0$, and
$T_0'=T_0e_1^2$ if $e_1\nmid T_0$.
Then $T_0'\mid R$ and $\sigma(T_0')=\sigma(T_0)+2e_1$, since $4e_1=0$.
Since $a+c=c'+2e_1$, we obtain
\[
\sigma(T_0'b^{n_2} ac)
=\sigma(T_0)+2e_1+n_2 b+c'+2e_1
=\sigma(T)=0.
\]
Thus $1\ne T_0'b^{n_2}ac\mid Ud^{-1}$, contradicting $U\in\A(G)$.
\end{itemize}

Thus $U'\in\A_{\max}(G)$, since $|U'|=10$. By Part 1,
$U'$ is standard. By Lemma~\ref{lem:certificate}, there is a surjective
homomorphism $\chi:G\to \Z/4\Z$ with $\chi(U')=0^6(1+4\Z)^4$.

We prove $\chi(U)=\chi(U')$. Since $\chi(U')=0^6(1+4\Z)^4$,
we have $\chi(x)\in\{0,1+4\Z\}$ for every $x\mid U'$.
In particular, this holds for $e_1,e_2,e_3$.
Since these elements form a basis of $G$ and $\chi$ is surjective,
at least one of $\chi(e_1),\chi(e_2),\chi(e_3)$ equals $1+4\Z$.

For each $i\in[1,3]$ and each $x\mid U'$ with $\phi(x)=c_i$,
we have $x-e_i\in 2G$, since $c_i=\phi(e_i)$. Hence
$\chi(x)-\chi(e_i)\in\chi(2G)=\{0,2+4\Z\}$.
Since both $\chi(x)$ and $\chi(e_i)$ belong to $\{0,1+4\Z\}$,
we obtain $\chi(x)=\chi(e_i)$.
If $\chi(e_i)=1+4\Z$ for two distinct indices $i$, then $\mathsf v_{1+4\Z}(\chi(U'))\ge6$, since the $c_i$ are distinct and $\mathsf v_{c_i}(\phi(U'))=3$ for each $i$.
This contradicts $\mathsf v_{1+4\Z}(\chi(U'))=4$.
Thus exactly one of $\chi(e_1),\chi(e_2),\chi(e_3)$ equals $1+4\Z$.

It suffices to prove $\chi(c)\chi(d)=\chi(c')\chi(d')$.
Since $\phi(a)=c_1$ and $\phi(c')=c_3$, we have $\chi(a)=\chi(e_1)$ and $\chi(c')=\chi(e_3)$.
The equality $\phi(d')=c_1+c_2+c_3$ implies $\chi(d')\equiv\chi(e_1)+\chi(e_2)+\chi(e_3) \equiv 1 \mod{2}$.
Since $\chi(d')\in\{0,1+4\Z\}$, it follows that $\chi(d')=1+4\Z$.
By \eqref{eq:second-projection-transformation},
$\chi(c)=\chi(e_1)+\chi(e_3)$ and $\chi(d)= (1+4\Z)-\chi(e_1)$.
If $\chi(e_1)=0$, then $(\chi(c),\chi(d))=(\chi(c'),\chi(d'))$.
If $\chi(e_1)=1+4\Z$, then $\chi(e_3)=0$ and
$(\chi(c),\chi(d))=(1+4\Z,0)=(\chi(d'),\chi(c'))$.
Hence $\chi(U)=\chi(U')=0^6(1+4\Z)^4$, and $U$ is standard by Lemma~\ref{lem:certificate}.
\end{proof}

For a nonstandard $U\in\A_{\max}(G)$, we have $\mathsf h(U)\ge2$ by
Lemmas~\ref{lem:three-pairs} and~\ref{lem:two-bases}, and $\mathsf h(U)\le3$ by
Lemma~\ref{lem:order-four}. Lemma~\ref{lem:h-three} rules out $\mathsf h(U)=3$, so
$\mathsf h(U)=2$. If $g_1,\ldots,g_m$ are the distinct terms of multiplicity
two in $U$, then $m\le3$ by Lemma~\ref{lem:order-four}. Thus
\begin{equation}\label{eq:r-range}
U=g_1^2\cdot \ldots \cdot g_m^2V,\qquad \text{with} \quad m \in [1,3],
\end{equation}
where $V$ is squarefree and $\supp (V)\cap \{g_1, \ldots, g_m\} = \emptyset$.

To characterize the sequences $U\in\F(G)$ for which $\phi(U)$ has form
\textnormal{(III)} of Lemma~\ref{lem:three-projections} and $U\in\A(G)$,
let $(e_1',e_2',e_3')$ be a basis of $G$, and let
$c_i=\phi({e_i'}) \in G/2G = \mathbb F_2^3$ for $i\in[1,3]$. Let
\[
u_1=c_1,\quad u_2=c_1+c_2,\quad
u_3=c_1+c_3,\quad u_4=c_1+c_2+c_3.
\]
For $u=\sum_{i=1}^3x_i c_i\in G/2G$, where $x_i\in\{0,1\}$, let
$\widehat u=\sum_{i=1}^3x_i{e_i'}\in G$. Then $2\widehat u=\varphi(u)$.
For $w_i,a_j\in G/2G = \mathbb F_2^3$, let
$z_j=\widehat u_j+\varphi(a_j)$ and
\begin{equation}\label{eq:lifting-parameterization}
U=\prod_{i=1}^3 {e_i'}({e_i'}+\varphi(w_i))
\prod_{j=1}^4\bigl(\widehat u_j+\varphi(a_j)\bigr).
\end{equation}
Define $w_{ik},a_{jk}\in\Ftwo$ by
$w_i=\sum_{k=1}^3w_{ik}c_k$ and $a_j=\sum_{k=1}^3a_{jk}c_k$.
We use $w_i=(w_{i1},w_{i2},w_{i3})$ and $a_j=(a_{j1},a_{j2},a_{j3})$.
For every $J\subseteq[1,4]$, define the integers $n_i(J)\in\{0,1\}$ and
$b_J\in G/2G$ by
\[
\sum_{j\in J}u_j=\sum_{i=1}^3n_i(J)c_i,\qquad
\varphi(b_J)=\sum_{j\in J}\widehat u_j+\sum_{n_i(J)=1}{e_i'}.
\]
We have $\phi(\sum_{j\in J}\widehat u_j)=\sum_{j\in J}u_j
=\phi(\sum_{n_i(J)=1}e_i')$. Since $\exp(G/2G)=2$, the sum defining
$\varphi(b_J)$ belongs to $2G$ and determines $b_J$ uniquely.

\begin{lemma}\label{lem:lifting-tests}
Let $U$ be the sequence in \eqref{eq:lifting-parameterization}, and suppose
that $(c_1+w_1,c_2+w_2,c_3+w_3)$ is a basis of $G/2G$.
Then $\sigma(U)=0$ if and only if
\begin{equation}\label{eq:lifting-sum}
a_1+a_2+a_3+a_4=c_1+w_1+w_2+w_3 \in G/2G \,.
\end{equation}
If \eqref{eq:lifting-sum} holds, then $U\in\A(G)$ if and only if none
of the seven membership conditions
\begin{equation}\label{eq:lifting-test}
b_J+\sum_{j\in J}a_j\in
\left\langle w_i:n_i(J)=1;\ c_i+w_i:n_i(J)=0\right\rangle
\end{equation}
holds, where
\begin{equation}\label{eq:lifting-subsets}
J\in\bigl\{\{1\},\{2\},\{3\},\{4\},\{1,2\},\{1,3\},\{1,4\}\bigr\}.
\end{equation}
If $U\in\A(G)$, then $U$ is standard if and only if
there is $k\in\{2,3\}$ such that
\begin{equation}\label{eq:standard-lifting-test}
w_{ik}=a_{jk}=0\quad\text{for all }i\in[1,3],\ j\in[1,4].
\end{equation}
\end{lemma}

\begin{proof}
For $i\in[1,3]$,
$e_i'+(e_i'+\varphi(w_i))=\varphi(c_i+w_i)$, and
$\widehat u_1+\widehat u_2+\widehat u_3+\widehat u_4
=\varphi(c_2+c_3)$. Hence
$\sigma(U)=\varphi(c_1+\sum_{i=1}^3 w_i+\sum_{j=1}^4a_j)$,
which is zero precisely when \eqref{eq:lifting-sum} holds.

Assume \eqref{eq:lifting-sum} and fix $\emptyset\ne J\subsetneq[1,4]$.
We determine when $\sigma(T)=0$ for some $T=(\prod_{j\in J}z_j)T_1T_2T_3$
with $T_i\mid e_i'(e_i'+\varphi(w_i))$ for $i\in[1,3]$.
Since $(c_1,c_2,c_3)$ is a basis, $\sigma(\phi(T))=0$ if and only if
$|T_i|=1$ whenever $n_i(J)=1$ and $|T_i|\in\{0,2\}$ whenever $n_i(J)=0$.
The subsequence $\prod_{j\in J}z_j\prod_{n_i(J)=1}e_i'$ has sum
$\varphi(b_J+\sum_{j\in J}a_j)$. If $n_i(J)=1$, replacing $e_i'$ by
$e_i'+\varphi(w_i)$ adds $\varphi(w_i)$ to the sum. If $n_i(J)=0$,
including both terms adds $\varphi(c_i+w_i)$. Now $T_1,T_2,T_3$ vary
independently, and $2G$ has exponent two. Hence $\sigma(T)=0$ for some
$T_1,T_2,T_3$ if and only if \eqref{eq:lifting-test} holds.

It is enough to check the seven subsets in \eqref{eq:lifting-subsets}.
For $J=\emptyset$, one has $T=T_1T_2T_3$. If $\sigma(\phi(T))=0$, then $T$
consists of complete pairs, since $(c_1,c_2,c_3)$ is a basis. The
corresponding elements $c_1+w_1,c_2+w_2,c_3+w_3$ are independent, so any nonempty
selection of complete pairs has nonzero sum in $G$. By
\eqref{eq:lifting-sum}, $\sigma(U)=0$, so $\sigma(UT^{-1})=-\sigma(T)$.
Passing from $T$ to $UT^{-1}$ replaces $J$ by $[1,4]\setminus J$ and each $T_i$ by
$e_i'(e_i'+\varphi(w_i))T_i^{-1}$. Thus $J=[1,4]$ is impossible for a proper
zero-sum subsequence, and complementary subsets have equivalent tests.

We calculate $b_J$ and $n_i(J)$ in \eqref{eq:lifting-test}. For $J=\{j\}$,
we have $\sum_i n_i(\{j\})c_i=u_j$ and
$\varphi(b_{\{j\}})=2\widehat u_j=\varphi(u_j)$, so
$b_{\{j\}}=u_j$. For $J=\{1,j\}$ with $j\in[2,4]$, we have
$\sum_i n_i(\{1,j\})c_i=c_1+u_j$. Since
$\widehat u_1=e_1'$ and $\sum_i n_i(\{1,j\})e_i'=\widehat u_j-e_1'$,
\[
\varphi(b_{\{1,j\}})
=e_1'+\widehat u_j+(\widehat u_j-e_1')
=2\widehat u_j=\varphi(u_j).
\]
Thus $b_{\{1,j\}}=u_j$.

Suppose that $U\in\A(G)$. To prove the necessity of \eqref{eq:standard-lifting-test},
assume that $U$ is standard. Since $|U|=10$, there is a surjective homomorphism
$\chi:G\to \Z/4\Z$ with $\chi(U)=0^6(1+4\Z)^4$ by Lemma~\ref{lem:certificate}.
Since $e_i'\mid U$, we have $\chi(e_i')\in\{0,1+4\Z\}$ for $i\in[1,3]$.

Let $\bar\chi:G/2G\to \mathbb F_2$ be induced by $\chi$ modulo two.
If $\chi(x)=t+4\Z$ with $t\in\Z$, then $\bar\chi(\phi(x))$ equals $0$ if $t$ is even and $1$ if $t$ is odd. This is well defined since $\chi(2G)\subseteq\{0,2+4\Z\}$.
If $\chi(e_2')=\chi(e_3')=0$, then $\chi(e_1')=1+4\Z$ by surjectivity.
In this case $\bar\chi(u_j)=\bar\chi(c_1)=1\in\mathbb F_2$ for $j\in[1,4]$. Since $\supp(\chi(U))\subseteq\{0,1+4\Z\}$, we obtain $\chi(z_j)=1+4\Z$ for every $j$ and $\chi(e_1')=\chi(e_1'+\varphi(w_1))=1+4\Z$.
Hence $\mathsf v_{1+4\Z}(\chi(U))\ge6$, a contradiction to $\mathsf v_{1+4\Z}(\chi(U))=4$.
Thus $\bar\chi$ is nonzero on $\langle c_2,c_3\rangle$, so exactly two of the
four elements $u_j\in c_1+\langle c_2,c_3\rangle$ satisfy $\bar\chi(u_j)=1$.
For each $i$, $\chi(e_i'+\varphi(w_i))=\chi(e_i')$, since both sides
belong to $\{0,1+4\Z\}$ and $\chi(\varphi(w_i))$ belongs to $\{0,2+4\Z\}$. Thus
$2|\{i\in[1,3]:\chi(e_i')=1+4\Z\}|=\mathsf v_{1+4\Z}(\chi(U))-2=2$.
There is therefore $k\in\{2,3\}$ with $\chi(e_k')=1+4\Z$
and $\chi(e_i')=0$ for $i\ne k$. Thus
$\chi(\varphi(w_i))=2w_{ik}$ and
$\chi(\varphi(a_j))=2a_{jk}$. In these equalities, $2w_{ik}$ denotes $0$ if $w_{ik}=0$ and $2+4\Z$ if $w_{ik}=1$, and similarly for $2a_{jk}$. Since
$\chi(e_i'),\chi(\widehat u_j)\in\{0,1+4\Z\}$ and
$\chi(e_i')+2w_{ik},\chi(\widehat u_j)+2a_{jk}\in\{0,1+4\Z\}$,
we obtain $w_{ik}=a_{jk}=0$ for all $i\in[1,3]$ and $j\in[1,4]$.

Conversely, if $k\in\{2,3\}$ satisfies \eqref{eq:standard-lifting-test},
let $\chi:G\to \Z/4\Z$ be the homomorphism
defined by $\chi(e_k')=1+4\Z$ and $\chi(e_i')=0$ for $i\ne k$.
Then $\chi(\varphi(w_i))=\chi(\varphi(a_j))=0$ for all $i,j$.
Since $k\in\{2,3\}$, exactly two of the four values
$\chi(z_j)=\chi(\widehat u_j)$ are equal to  $1+4\Z$ and two are equal to $0$.
Moreover, $\chi\bigl(\prod_{i=1}^3 e_i'(e_i'+\varphi(w_i))\bigr)=0^4(1+4\Z)^2$.
Hence $\chi(U)=0^6(1+4\Z)^4$, and Lemma~\ref{lem:certificate} shows that $U$ is standard.
\end{proof}

\begin{lemma}\label{lem:r-not-one}
Let $U=g_1^2\cdot \ldots \cdot g_m^2V\in\A_{\max}(G)$, where
$\mathsf h(U)=2$,  $g_1,\ldots,g_m \in G$ are pairwise distinct,
$V$ is squarefree, and $\supp (V) \cap \{g_1, \ldots, g_m\} = \emptyset$. Then $m\ne1$.
\end{lemma}

\begin{proof}
Assume to the contrary that $m=1$. By Lemma~\ref{lem:three-projections},
there is a basis $(c_1,c_2,c_3)$ of $G/2G$ with respect to which
$\phi(U)$ has one of the three forms in the lemma.
For any three pairs $x_i y_i$ with
$\prod_{i=1}^3x_i y_i\mid U$ and $\phi(x_i)=\phi(y_i)=c_i$,
Lemma~\ref{lem:two-bases} shows that the elements
$c_i'=\varphi^{-1}(x_i+y_i)$ form a basis of $G/2G$, and
$x_i=y_i$ for some $i\in[1,3]$. We obtain a contradiction in each of the three cases.

We assert that $\mathsf v_{\phi(g_1)}(\phi(U))=2$.
Since $g_1^2\mid U$, it follows from Lemma~\ref{lem:three-projections} that
$\phi(g_1)\in\{c_1,c_2,c_3\}$ and $\mathsf v_{\phi(g_1)}(\phi(U))\in\{2,3\}$.
If $\mathsf v_{\phi(g_1)}(\phi(U))=3$, then $g_1^2x\mid U$ for some $x\ne g_1$
with $\phi(x)=\phi(g_1)$, since $\mathsf h(U)=2$.
Since $g_1$ is the only term of multiplicity two, there would then be a pair
$x_i y_i\mid U$ with $x_i\ne y_i$ and $\phi(x_i)=\phi(y_i)=c_i$
for each $i\in[1,3]$, a contradiction to Lemma~\ref{lem:two-bases}.
Thus $\mathsf v_{\phi(g_1)}(\phi(U))=2$, which excludes form
\textnormal{(I)} of Lemma~\ref{lem:three-projections}.

To control pair sums among distinct $x,y, z \in \supp ( U)$ with
$\phi(x)=\phi(y)=\phi(z)=c_i$, let
\[
D_i=\{\varphi^{-1}(x+y),\varphi^{-1}(x+z),\varphi^{-1}(y+z)\}.
\]
Since $x,y,z$ are distinct, so are $x+y,x+z,y+z$.
Their sum is $2x+2y+2z=3\varphi(c_i)=\varphi(c_i)$. Hence
\begin{equation}\label{eq:r-one-half-sums}
|D_i|=3,\qquad \sum_{c'\in D_i}c'=c_i.
\end{equation}

Suppose that $\phi(U)$ has form \textnormal{(II)} in Lemma~\ref{lem:three-projections}.
For each $i\in\{1,2\}$,
$|\phi^{-1}(c_i)\cap\supp(U)|=3$. Moreover, $\phi(g_1)=c_3$ and
$\sigma(g_1^2)=2g_1=\varphi(c_3)$.
Let $\pi:G/2G\to(G/2G)/\langle c_3\rangle$ be the canonical epimorphism. For every $c_1'\in D_1$ and $c_2'\in D_2$, Lemma~\ref{lem:two-bases},
applied to the pairs defining $c_1',c_2'$ and to $g_1^2$, shows that
$(c_1',c_2',c_3)$ is a basis. Thus $\pi(c_1')\ne\pi(c_2')$ and
$\pi(c_1'),\pi(c_2')\ne0$. In particular, $\pi(D_1)\cap\pi(D_2)=\emptyset$
and $0\notin\pi(D_1)\cup\pi(D_2)$. For $i\in\{1,2\}$, we have
$|\pi(D_i)|\ge2$, since each coset of $\ker\pi$ has two elements whereas
$|D_i|=3$. Thus $|\pi(D_1)\cup\pi(D_2)|\ge4$, whereas
$|((G/2G)/\langle c_3\rangle)\setminus\{0\}|=3$, a contradiction. 

Suppose that $\phi(U)$ has form \textnormal{(III)}
in Lemma~\ref{lem:three-projections}. Interchanging $c_2,c_3$
if necessary, we may suppose that $\phi(g_1)=c_3$.
Let $e_3=g_1$, and let $xy\mid U$ satisfy $\phi(x)=\phi(y)=c_2$.
Then $x\ne y$. Let $c_2'=\varphi^{-1}(x+y)$ and
$H=\langle c_2',c_3\rangle\le G/2G$.
For every $c'\in D_1$, Lemma~\ref{lem:two-bases}, applied to
the pair defining $c'$, to $xy$, and to $g_1^2$, shows that
$(c',c_2',c_3)$ is a basis. Therefore
$|H|=4$ and $D_1\subseteq(G/2G)\setminus H$.
Since $\sum_{c\in(G/2G)\setminus H}c=0$, it follows from \eqref{eq:r-one-half-sums}
that $\big((G/2G)\setminus H\big)\setminus D_1=\{c_1\}$. Consequently,
\begin{equation}\label{eq:r-one-plane}
D_1=\{c_1+c_2',c_1+c_3,c_1+c_2'+c_3\},\qquad c_1\notin H.
\end{equation}
Thus $(c_1,c_2',c_3)$ is a basis, so
$c_2'\in c_2+\langle c_1,c_3\rangle$. Also $c_2'\ne c_2$, since otherwise
$x+y=\varphi(c_2)=2x$ and thus $x=y$. Hence
\[
c_2'\in\{c_1+c_2,\ c_2+c_3,\ c_1+c_2+c_3\}.
\]

To apply Lemma~\ref{lem:lifting-tests}, we specify the basis
$(e_1',e_2',e_3')$ in \eqref{eq:lifting-parameterization}.
For distinct $s,t\in\phi^{-1}(c_1)\cap\supp(U)$, we have
$s-t=s+t-\varphi(c_1)$. By \eqref{eq:r-one-plane},
the three pairwise differences are
$\varphi(c_2')$, $\varphi(c_3)$, and $\varphi(c_2'+c_3)$.
The pairs with differences $\varphi(c_2')$ and $\varphi(c_3)$ have a
common term $e_1'$, so $e_1'(e_1'+\varphi(c_2'))(e_1'+\varphi(c_3))\mid U$.
Let $e_2'=x$ and $e_3'=e_3$.
Then $(e_1',e_2',e_3')$ is a basis of $G$.
In \eqref{eq:lifting-parameterization}, let $e_1'(e_1'+\varphi(c_3))$ be the pair over $c_1$, so that $z_1=e_1'+\varphi(c_2')$.
Thus
\[
w_1=c_3,\qquad w_2=c_2'+c_2,\qquad w_3=0,\qquad a_1=c_2'.
\]
Indeed, $\varphi(w_2)=y-x=x+y-2x=\varphi(c_2'+c_2)$.
The elements $c_1+w_1,c_2+w_2,c_3+w_3$ form a basis by
Lemma~\ref{lem:two-bases}, applied to
$e_1'(e_1'+\varphi(c_3))$, $xy$, and $g_1^2$. Thus
Lemma~\ref{lem:lifting-tests} applies to $U$, and \eqref{eq:lifting-sum} becomes
\begin{equation}\label{eq:r-one-total-sum}
a_2+a_3+a_4=c_1+c_2+c_3.
\end{equation}

Suppose first that $c_2'\in\{c_1+c_2,c_1+c_2+c_3\}$.
Since $U\in\A(G)$, it follows from Lemma~\ref{lem:lifting-tests} for $J=\{2\}$ and
$J=\{1,2\}$ that $c_1+c_2+a_2\notin\langle c_1,c_3\rangle$ and
$c_1+c_2+c_2'+a_2\notin\langle c_1,c_3\rangle$, respectively.
The two elements differ by $c_2'\notin\langle c_1,c_3\rangle$,
so they lie in distinct cosets of $\langle c_1,c_3\rangle$, a
contradiction to $[G/2G:\langle c_1,c_3\rangle]=2$.

It remains to exclude $c_2'=c_2+c_3$, for which $w_1=w_2=c_3$.
Since $U\in\A(G)$, it follows from Lemma~\ref{lem:lifting-tests} for $J=\{1,2\}$ and
$J=\{1,4\}$ that $c_1+c_3+a_2\notin\langle c_1,c_3\rangle$ and
$c_1+a_4\notin\langle c_1,c_3\rangle$, respectively. Hence $a_{22}=a_{42}=1$.
For $J=\{2\}$ and $J=\{4\}$, condition \eqref{eq:lifting-test} fails, so
$c_1+c_2+a_2\notin\langle c_3\rangle$ and
$c_1+c_2+c_3+a_4\notin\langle c_3\rangle$, respectively.
Since $a_{22}=a_{42}=1$, we obtain $a_{21}=a_{41}=0$.
For $J=\{3\}$, we obtain $c_1+c_3+a_3\notin\langle c_2,c_3\rangle$,
so $a_{31}=0$,
a contradiction to $a_{21}+a_{31}+a_{41}=1$ from \eqref{eq:r-one-total-sum}.
\end{proof}

\begin{lemma}\label{lem:finite-lifting}
Let $U=g_1^2\cdot \ldots \cdot g_m^2V\in\A_{\max}(G)$ be nonstandard, where $\mathsf h(U)=2$,
 $g_1,\ldots,g_m \in G$ are pairwise distinct, $V$ is squarefree,
	and $\supp(V)\cap\{g_1,\ldots,g_m\}=\emptyset$.
\begin{enumerate}
\item 	Then $m\in\{2,3\}$, and $\phi(U)$ has form
	\textnormal{(III)} in Lemma~\ref{lem:three-projections}.
	
\item	There is a basis $(e_1,e_2,e_3)$ of $G$ such that $U$ has
	one of the forms
	\textnormal{(\ref{item:main-ii})--(\ref{item:main-iii})}
	of Theorem~\ref{thm:main} if $m=3$, and one of the forms
	\textnormal{(\ref{item:main-iv})--(\ref{item:main-v})}
	if $m=2$.
	Conversely, every sequence of forms \textnormal{(\ref{item:main-ii})--(\ref{item:main-v})}
	in Theorem~\ref{thm:main} is nonstandard
	and belongs to $\A_{\max}(G)$.
\end{enumerate}
\end{lemma}

\begin{proof}
1. By \eqref{eq:r-range}, we have $m \in [1,3]$, and Lemma~\ref{lem:r-not-one} excludes $m=1$.
Lemma~\ref{lem:first-two-projections}.1 excludes form
\textnormal{(I)} in Lemma~\ref{lem:three-projections}.
If $\phi(U)$ has form \textnormal{(II)}
in Lemma~\ref{lem:three-projections}, then
$\mathsf v_{c_3}(\phi(U))=2$ and $\mathsf v_c(\phi(U))\le1$
for $c\in(G/2G)\setminus\{c_1,c_2,c_3\}$.
Since $\mathsf v_{c_3}(\phi(U))=2$, at most one of
$g_1^2,\ldots,g_m^2$ can have both terms in $\phi^{-1}(c_3)$.
Thus, since $m\ge2$, we have $\phi(g_i)\in\{c_1,c_2\}$ for some $i\in[1,m]$, and
Lemma~\ref{lem:first-two-projections}.2 shows that $U$ is standard,
a contradiction. Hence $\phi(U)$ has form \textnormal{(III)}
in Lemma~\ref{lem:three-projections}.

2. We first show that there is a basis for which \eqref{eq:lifting-parameterization}
holds with $|\{i\in[1,3]:w_i=0\}|=m$.
By Lemma~\ref{lem:three-pairs}, there are three pairs $x_i y_i$ with
$\prod_{i=1}^3x_i y_i\mid U$, $\phi(x_i)=\phi(y_i)$ for $i\in[1,3]$,
and $g_j^2=x_i y_i$ for some $i\in[1,3]$ for each $j\in[1,m]$.
Indeed, $\sum_{c\in(G/2G)\setminus\{0\}}\lfloor\mathsf v_c(\phi(V))/2\rfloor=3-m$, since $\phi(U)=\phi(V)\prod_{j=1}^m\phi(g_j)^2$.
Relabel the three pairs so that $\phi(x_1)$ is the unique element of multiplicity three in $\phi(U)$.
Let $e_i'=x_i$ for $i\in[1,3]$. By Lemma~\ref{lem:two-bases},
the elements $c_i=\phi(e_i')$ form a basis of $G/2G$, so $(e_1',e_2',e_3')$
is a basis of $G$. In \eqref{eq:lifting-parameterization},
$y_i=e_i'+\varphi(w_i)$, so $w_i=0$ precisely when $x_i=y_i$.
Hence $|\{i:w_i=0\}|=m$. Since $x_i+y_i=\varphi(c_i+w_i)$,
$(c_1+w_1,c_2+w_2,c_3+w_3)$ is also a basis of $G/2G$ by Lemma~\ref{lem:two-bases}.
Moreover, $\phi(U\prod_{i=1}^3(x_i y_i)^{-1})=u_1u_2u_3u_4$,
so Lemma~\ref{lem:lifting-tests} applies. Since $U\in\A(G)$,
\eqref{eq:lifting-sum} holds and \eqref{eq:lifting-test} fails for every $J$ in \eqref{eq:lifting-subsets}.
Moreover, \eqref{eq:standard-lifting-test} fails for each $k \in \{2,3\}$ since $U$ is nonstandard.

We first determine the possibilities for $m=3$, for which $w_1=w_2=w_3=0$.
Since \eqref{eq:lifting-test} fails for $J=\{1\},\{1,2\},\{1,3\}$,
we obtain from \eqref{eq:lifting-sum}
\begin{equation}\label{eq:r-three-coordinates}
a_1=(0,a_{12},a_{13}),\ a_2=(a_{21},a_{12},a_{23}),\ a_3=(a_{31},a_{32},a_{13}),\ a_4=(1+a_{21}+a_{31},a_{32},a_{23}) \in G/2G=\mathbb F_2^3 .
\end{equation}
The failure of \eqref{eq:lifting-test} for the remaining subsets
$J=\{2\},\{3\},\{4\},\{1,4\}$ is equivalent to
\begin{equation}\label{eq:r-three-conditions}
a_{12}a_{21}=0,\quad a_{13}a_{31}=0,\quad
(1+a_{21}+a_{31})a_{32}a_{23}=0,\quad
(a_{12}+a_{32})(a_{13}+a_{23})=0.
\end{equation}
For $J=\{2\}$, the subgroup in \eqref{eq:lifting-test} is $\langle c_3\rangle$.
Thus $b_{\{2\}}+a_2=(1+a_{21},1+a_{12},a_{23})\notin\langle c_3\rangle$
if and only if $(a_{21},a_{12})\ne(1,1)$, or equivalently $a_{12}a_{21}=0$.
The remaining three equations follow from the failure of \eqref{eq:lifting-test}
for $J=\{3\},\{4\},\{1,4\}$, respectively.

We show that, after interchanging $e_2'$ and $e_3'$ if necessary,
$(a_1,a_2,a_3,a_4)$ is one of the two quadruples in \eqref{eq:three-pairs-representatives}.
Since $U$ is nonstandard, it follows from \eqref{eq:standard-lifting-test} that
$(a_{12},a_{32})\ne(0,0)$ and $(a_{13},a_{23})\ne(0,0)$.
If $a_{12}=a_{13}=0$, then $a_{32}=a_{23}=1$, a contradiction to
$(a_{12}+a_{32})(a_{13}+a_{23})=0$ in \eqref{eq:r-three-conditions}.
Interchanging $e_2'$ and $e_3'$, with the corresponding relabeling of $c_2,c_3$
and $z_2,z_3$, interchanges $a_{12}$ and $a_{13}$. Thus we may assume $a_{12}=1$. Then
$a_{21}=0$ since $a_{12}a_{21}=0$.
If $a_{13}=0$, then $a_{23}=1$ since $(a_{13},a_{23})\ne(0,0)$,
and \eqref{eq:r-three-conditions} implies $a_{31}=a_{32}=1$.
If $a_{13}=1$, then $a_{31}=0$. The last two equalities in
\eqref{eq:r-three-conditions} become $a_{32}a_{23}=0$ and
$(1+a_{32})(1+a_{23})=0$, so $(a_{32},a_{23})\in\{(1,0),(0,1)\}$.
When $a_{12}=a_{13}=1$, interchanging $e_2'$ and $e_3'$ interchanges
$a_{32}$ and $a_{23}$, so we may assume $(a_{32},a_{23})=(1,0)$.
Substituting in \eqref{eq:r-three-coordinates}, we obtain
\begin{equation}\label{eq:three-pairs-representatives}
(a_1,a_2,a_3,a_4)\in\bigl\{\bigl((0,1,0),(0,1,1),(1,1,0),(0,1,1)\bigr),\ \bigl((0,1,1),(0,1,0),(0,1,1),(1,1,0)\bigr)\bigr\}.
\end{equation}
With $(e_1,e_2,e_3)=(e_1',e_2',e_3')$, the two quadruples in
\eqref{eq:three-pairs-representatives} correspond to forms
\textnormal{(\ref{item:main-ii})} and
\textnormal{(\ref{item:main-iii})}, respectively.

We next determine the possibilities for $m=2$. First suppose that $w_2=w_3=0$.
Since $m=2$, $|\{0,w_1,a_1\}|=3$, and $\phi^{-1}(c_1)\cap\supp(U)$ consists of
\[
{e_1'},\qquad {e_1'}+\varphi(w_1),\qquad z_1={e_1'}+\varphi(a_1).
\]
By Lemma~\ref{lem:two-bases}, applied to each pair in
$e_1'(e_1'+\varphi(w_1))(e_1'+\varphi(a_1))$
together with ${e_2'}^2$ and ${e_3'}^2$, we have
$c_1+w_1,c_1+a_1,c_1+w_1+a_1\notin\langle c_2,c_3\rangle$.
Hence $\{w_1,a_1,w_1+a_1\}\subseteq\langle c_2,c_3\rangle\setminus\{0\}$.
Since $|\{w_1,a_1,w_1+a_1\}|=3$, we obtain
\[
\{w_1,a_1,w_1+a_1\}=\{c_2,c_3,c_2+c_3\} \subseteq G/2G .
\]
The differences between the three terms of $U$ in $\phi^{-1}(c_1)$ are
$\varphi(c_2),\varphi(c_3),\varphi(c_2+c_3)$. Let $e_1'$ denote the unique term common to the pairs with differences
$\varphi(c_2)$ and $\varphi(c_3)$.
Then $e_1'(e_1'+\varphi(c_2))(e_1'+\varphi(c_3))\mid U$.
Let $x_1=e_1'$ and $y_1=e_1'+\varphi(c_2)$. The third term is
$z_1=e_1'+\varphi(c_3)$, so $w_1=c_2$ and $a_1=c_3$.
Since \eqref{eq:lifting-test} fails for $J=\{2\},\{1,2\},\{1,3\}$,
we obtain in turn $a_{21}=0$, $a_{22}=1$, and $a_{33}=1$. Hence, by \eqref{eq:lifting-sum},
\[
a_2=(0,1,a_{23}),\qquad a_3=(a_{31},a_{32},1),\qquad
a_4=(1+a_{31},a_{32},a_{23}) \ \in \ G/2G = \mathbb F_2^3 .
\]
For $J=\{3\},\{4\},\{1,4\}$, the same condition fails, so
$a_{31}=0$, $a_{23}=0$, and $a_{32}=0$, respectively.
Thus, when $w_2=w_3=0$, we obtain the first quadruple in \eqref{eq:r-two-representatives}.

We now consider $w_1=0$.
After interchanging $e_2',e_3'$ and relabeling $c_2,c_3$ and $z_2,z_3$ accordingly if necessary, we may assume that $w_3=0$.
By Lemma~\ref{lem:two-bases}, $(c_1,c_2+w_2,c_3)$ is a basis.
Hence $c_2+w_2\notin\langle c_1,c_3\rangle$, so $1+w_{22}\ne0$ and $w_{22}=0$.
Since $m=2$ and $w_1=w_3=0$, we have $w_2\ne0$.
Consequently, $w_2\in\{c_1,c_3,c_1+c_3\}$.
Suppose that $w_2=c_1$. Since \eqref{eq:lifting-test} fails for
$J=\{1\},\{2\},\{1,2\},\{1,3\}$,
we obtain from \eqref{eq:lifting-sum}
\[
a_1=(0,0,a_{13}),\quad a_2=(a_{21},0,a_{23}),\quad a_3=(a_{31},a_{32},a_{13}),\quad a_4=(a_{21}+a_{31},a_{32},a_{23}).
\]
If $a_{13}=0$, then $a_1=0$ and $z_1=e_1'$, whence
$\mathsf v_{e_1'}(U)=3$, a contradiction to $\mathsf h(U)=2$. Hence $a_{13}=1$.
For $J=\{3\}$, condition \eqref{eq:lifting-test} fails, so $a_{31}=a_{32}$.
For $J=\{4\}$ and $J=\{1,4\}$, the subgroup in
\eqref{eq:lifting-test} is $\langle c_1\rangle$, and
$b_J+\sum_{j\in J}a_j$ equals
$(1+a_{21}+a_{31},1+a_{32},1+a_{23})$ and
$(1+a_{21}+a_{31},1+a_{32},a_{23})$, respectively.
If $a_{32}=1$, then \eqref{eq:lifting-test} holds for $J=\{4\}$ when $a_{23}=1$
and for $J=\{1,4\}$ when $a_{23}=0$, a contradiction to $U\in\A(G)$ by
Lemma~\ref{lem:lifting-tests}.
Hence $a_{31}=a_{32}=0$. Since $w_{i2}=a_{j2}=0$ for all $i,j$, the
sequence $U$ is standard by \eqref{eq:standard-lifting-test}, a contradiction.

Suppose that $w_2=c_1+c_3$. Since
\eqref{eq:lifting-test} fails for $J=\{2\}$, $\{1,2\}$, $\{1\}$, and $\{1,4\}$,
we have $a_{22}=a_{12}=a_{11}=a_{42}=0$. Hence $a_{32}=0$ by \eqref{eq:lifting-sum}.
Thus $w_{i2}=a_{j2}=0$ for every $i,j$, and \eqref{eq:standard-lifting-test}
would make $U$ standard.

It remains to determine the parameters when $w_2=c_3$. Since
\eqref{eq:lifting-test} fails for $J=\{1\}$, $\{1,2\}$, and $\{1,4\}$,
we have $a_{11}=0$ and $a_{12}=a_{22}=a_{42}$.
Then $a_{32}=a_{12}$ by \eqref{eq:lifting-sum}.
Since $w_{i2}=0$ for every $i$ and $U$ is not standard, \eqref{eq:standard-lifting-test}
forces $a_{12}=a_{22}=a_{32}=a_{42}=1$.
Since \eqref{eq:lifting-test} fails for $J=\{1,3\}$, we have $a_{13}=a_{33}$.
For $J=\{2\},\{4\}$ we obtain $a_{21}=a_{41}=0$, respectively.
Hence $a_{31}=1$ by \eqref{eq:lifting-sum}.
Now \eqref{eq:lifting-test} fails for $J=\{3\}$, so $a_{13}=a_{33}=1$.
Finally, $a_{43}=1+a_{23}$ by \eqref{eq:lifting-sum}.
Thus
\[
a_1=(0,1,1),\quad a_2=(0,1,a_{23}),\quad a_3=(1,1,1),\quad a_4=(0,1,1+a_{23}).
\]
If $a_{23}=1$, replacing $e_2'$ by $e_2'+2e_3'$ interchanges the two terms $e_2'$ and $e_2'+\varphi(c_3)$ of the pair.
Since $u_2=c_1+c_2$ and $u_4=c_1+c_2+c_3$, the four parameters in the new basis are $a_1,a_2+c_3,a_3,a_4+c_3$, with the same $w_i$ for each $i$.
Hence we may assume $a_{23}=0$.
For $m=2$ we have obtained
\begin{equation}\label{eq:r-two-representatives}
(a_1,a_2,a_3,a_4)\in\bigl\{\bigl((0,0,1),(0,1,0),(0,0,1),(1,0,0)\bigr),\ \bigl((0,1,1),(0,1,0),(1,1,1),(0,1,1)\bigr)\bigr\}.
\end{equation}
For $(w_1,w_2,w_3)=(c_2,0,0)$, the first quadruple in \eqref{eq:r-two-representatives}
corresponds to form \textnormal{(\ref{item:main-iv})} with $(e_1,e_2,e_3)=(e_2',e_3',e_1')$.
For $(w_1,w_2,w_3)=(0,c_3,0)$, the second quadruple corresponds to
form \textnormal{(\ref{item:main-v})} with $(e_1,e_2,e_3)=(e_1',e_3',e_2')$.

We now verify the converse for the four quadruples in
\eqref{eq:three-pairs-representatives} and \eqref{eq:r-two-representatives}.
In each case \eqref{eq:lifting-sum} holds and $(c_1+w_1,c_2+w_2,c_3+w_3)$
is a basis of $G/2G$. For $m=3$, both quadruples in
\eqref{eq:three-pairs-representatives} satisfy
\eqref{eq:r-three-coordinates} and \eqref{eq:r-three-conditions}.
For $m=2$, substitute the two quadruples in
\eqref{eq:r-two-representatives} into \eqref{eq:lifting-test},
with $(w_1,w_2,w_3)=(c_2,0,0)$ and $(0,c_3,0)$, respectively.
For $i\in[1,3]$, let $p_i:G/2G\to\Ftwo$ be the homomorphism
defined by $p_i(c_i)=1$ and $p_i(c_j)=0$ for $j\ne i$.
For the seven sets $J$ in the order of \eqref{eq:lifting-subsets},
let the corresponding homomorphisms $f_J$ be
$p_1,p_1,p_1,p_3,p_1+p_2,p_3,p_1+p_2$ when $w_1=c_2$, and
$p_1,p_1,p_2+p_3,p_1,p_2,p_2+p_3,p_2$ when $w_2=c_3$.
Then $f_J(w_i)=0$ if $n_i(J)=1$, $f_J(c_i+w_i)=0$ if $n_i(J)=0$,
and $f_J(b_J+\sum_{j\in J}a_j)=1$. Thus \eqref{eq:lifting-test} fails for every $J$
in \eqref{eq:lifting-subsets}. For instance, when $w_2=c_3$ and $J=\{3\}$,
the subgroup is $\langle c_2+c_3\rangle$, $b_J+a_3=c_2$, and
$(p_2+p_3)(c_2+c_3)=0\ne1=(p_2+p_3)(c_2)$.
Thus each of the four corresponding sequences $U$ belongs to $\A(G)$ by
Lemma~\ref{lem:lifting-tests}. For each such $U$ and each $k\in\{2,3\}$, the parameters satisfy
$\{w_{1k},w_{2k},w_{3k},a_{1k},a_{2k},a_{3k},a_{4k}\}\ne\{0\}$,
so $U$ is nonstandard by \eqref{eq:standard-lifting-test}.
Moreover, $\mathsf h(U)=2$ and $|\{g\in G:\mathsf v_g(U)=2\}|=m$.
Each sequence has length $10$ and therefore belongs to $\A_{\max}(G)$
by Corollary~\ref{cor:numerical-constants}.
\end{proof}

\subsection{Proof of the classification}\label{sec:main-proof}

\begin{proof}[Proof of Theorem~\ref{thm:main}]

(i) We first prove that every $U\in\A_{\max}(G)$ has one of the five forms.
If $U$ is standard, then it has form \textnormal{(\ref{item:main-standard})} by definition.

If $U$ is nonstandard, then by \eqref{eq:r-range} we have
$U=g_1^2\cdot \ldots \cdot g_m^2V$, where $g_1, \ldots, g_m$ are distinct,  $V$ is squarefree and $\supp (V) \cap \{g_1, \ldots, g_m\}=\emptyset$.
By Lemma~\ref{lem:finite-lifting}, $U$ has one of the forms
\textnormal{(\ref{item:main-ii})--(\ref{item:main-v})}.

(ii) We now prove that each listed sequence $U$ belongs to $\mathcal A_{\max}(G)$. Suppose first that $U$ has form \textnormal{(\ref{item:main-standard})}.
For $H=\langle e_1,e_2\rangle$, we have $S\in\A(H)$ and $|S|=7$ by Lemma~\ref{lem:rank-two}.
Since $\sum_{i=1}^4s_i=g$ and $4e_3=0$, we have
$\sigma(U)=0$ and $|U|=10$. Let $1\ne T\mid U$ satisfy $\sigma(T)=0$.
Since $e_3+H$ has order $4$ in $G/H$,
$|T_{e_3+H}|\in\{0,4\}$. If $|T_{e_3+H}|=0$, then
$1\ne T\mid g^{-1}S$ and $\sigma(T)=0$, a contradiction to $S\in\A(H)$.
Hence $T=\prod_{i=1}^4(e_3+s_i)T'$ for some
$T'\mid g^{-1}S$, and $\sigma(gT')=\sigma(T)=0$.
Since $1\ne gT'\mid S$ and $S\in\A(H)$,
we obtain $gT'=S$ and $T=U$.
Thus form \textnormal{(\ref{item:main-standard})} is standard and
belongs to $\A_{\max}(G)$.

The converse assertion in Lemma~\ref{lem:finite-lifting} shows that
every sequence in
\textnormal{(\ref{item:main-ii})--(\ref{item:main-v})}
belongs to $\A_{\max}(G)$ and is nonstandard.

(iii) To distinguish the five forms under changes of basis, observe that standardness is preserved by automorphisms of $G$. By definition and Lemma~\ref{lem:finite-lifting}, only form \textnormal{(\ref{item:main-standard})} is standard. Forms
\textnormal{(\ref{item:main-ii})--(\ref{item:main-iii})} satisfy
$|\{g\in G:\mathsf v_g(U)=2\}|=3$, whereas forms
\textnormal{(\ref{item:main-iv})--(\ref{item:main-v})} satisfy
$|\{g\in G:\mathsf v_g(U)=2\}|=2$.
In each of forms \textnormal{(\ref{item:main-ii})--(\ref{item:main-v})},
let $c\in G/2G$ be the unique element with $\mathsf v_c(\phi(U))=3$.
Then $|\phi^{-1}(c)\cap\supp(U)|=3$ in form
\textnormal{(\ref{item:main-iv})}, and $|\phi^{-1}(c)\cap\supp(U)|=2$
in form \textnormal{(\ref{item:main-v})}.
Finally, in each of forms
\textnormal{(\ref{item:main-ii})--(\ref{item:main-iii})},
$\phi^{-1}(c)\cap\supp(U)=\{x,y\}$ for distinct $x,y$.
Since $x-y\in2G$, we have $x-y=y-x$.
In form \textnormal{(\ref{item:main-ii})},
$(e_1+2e_2)-e_1=2e_2\in\{2g:g\in G,\ \mathsf v_g(U)=2\}$,
whereas in form \textnormal{(\ref{item:main-iii})},
$(e_1+2e_2+2e_3)-e_1=2e_2+2e_3\notin\{2g:g\in G,\ \mathsf v_g(U)=2\}$.
Every automorphism of $G$ preserves multiplicities and induces an
automorphism of $G/2G$. It therefore preserves the size of
$\phi^{-1}(c)\cap\supp(U)$ and the condition
$x-y\in\{2g:g\in G,\ \mathsf v_g(U)=2\}$ in forms
\textnormal{(\ref{item:main-ii})} and \textnormal{(\ref{item:main-iii})}.
In form \textnormal{(\ref{item:main-standard})}, let $g=e_1+e_2$ and $S=e_1^3e_2^3g$.
Then $(s_1,s_2,s_3,s_4)=(0,0,0,g)$ and $(0,0,e_1,e_2)$ give $|\supp(U)|=4$ and $|\supp(U)|=5$, respectively.
For each of forms \textnormal{(\ref{item:main-ii})--(\ref{item:main-v})}, any two choices of the ordered basis are related by an automorphism of $G$.
\end{proof}

\section{The catenary degree of \texorpdfstring{$\B(C_4^3)$}{B(C4 cubed)}} \label{sec:catenary}

The goal of this section is to determine the catenary degree and the maximum of the set of distances of the monoid $\mathcal B (C_4^3)$ (see Theorem \ref{thm:catenary}). We start with the definition of the catenary degree and related invariants in the setting of atomic monoids. This more general setting will be needed for our results on transfer Krull monoids in Section \ref{sec:arithmetic}. 

Let $H$ be an atomic monoid and (for simplicity of notation) we suppose that all length sets are finite. To define a {\it distance function} $\mathsf d \colon \mathsf Z (H) \times \mathsf Z (H) \to \N_0$, let $z,z'\in\mathsf Z(H)$ and order the atoms so that 
\[
z = u_1 \cdot \ldots \cdot u_{k} v_1 \cdot \ldots \cdot v_m \quad \text{and} \quad z' = u_1 \cdot \ldots \cdot u_{k} w_1 \cdot \ldots \cdot w_n \,,
\]
where  $k, m, n \in \N_0$, all $u_i, v_j, w_h \in \mathcal A (H_{\red})$, and $\{v_1, \ldots, v_m\} \cap \{w_1, \ldots, w_n\} = \emptyset$. Then  $\gcd (z,z')=u_1 \cdot \ldots \cdot u_k$, and we define $\mathsf d (z,z')=\max \{m,n\}$. The catenary degree $\mathsf c (a)$ of an element $a \in H$ is the smallest $N \in \N_0$ with the following property.
\begin{itemize}
\item[] For any two factorizations $z, z' \in \mathsf Z (a)$, there is a chain of factorizations $z=z_0, z_1, \ldots, z_{\ell-1},z_\ell=z' \in \mathsf Z (a)$ with $\mathsf d (z_{i}, z_{i-1}) \le N$ for all $i \in [1,\ell]$.
\end{itemize}
By definition, we have $\mathsf c (a) \le \max \mathsf L (a)$. We define the {\it catenary degree} of $H$ by
\[
\mathsf c (H) = \sup \{ \mathsf c (a) \colon a \in H \} \in \N_0 \cup \{\infty\} \,.
\]
The monoid $H$ is factorial if and only if $\mathsf c (H)=0$. For large classes of Krull monoids, the catenary degree is studied via the auxiliary invariant $\daleth (H)$, which is much easier to handle than $\mathsf c (H)$. We define
\[
\daleth (H) = \sup \big\{ \min ( L \setminus \{2\} ) \colon 2 \in L \in \mathcal L (H) \big\} \,,
\]
with the convention that $\min \emptyset = \sup \emptyset = 0$. If $\Delta (H) \ne \emptyset$, then $\daleth (H) \le 2 + \sup \Delta (H)$. 
The next lemma summarizes the relationship between all these invariants in the setting of monoids of zero-sum sequences (for its assumption see \eqref{basic-Davenport} and Lemma \ref{lem:p-group}). We use the abbreviations $\mathsf c (G) := \mathsf c \big( \mathcal B (G) \big)$ and $\daleth (G) := \daleth \big( \mathcal B (G) \big)$.
The interplay with transfer Krull monoids will be discussed in Section \ref{sec:arithmetic}.

\begin{lemma} \label{basic-catenary}
Let $G = C_{n_1} \oplus \ldots \oplus C_{n_r}$ with $1 < n_1 \mid \ldots \mid n_r$ be a finite abelian group with $|G| > 2$ and suppose that $\mathsf D (G) = 1 + \sum_{i=1}^r (n_i-1)$.
\begin{enumerate}
\item $\daleth (G) = 2 + \max \Delta (G) = \mathsf c (G)$.

\item $3 \le \max \Big\{ n_r, 1 + \sum_{i=1}^r \lfloor n_i/2 \rfloor \Big\} \le \mathsf c (G) \le \mathsf D (G)$.

\item $\mathsf c (G) = \mathsf D (G)$ if and only if $G$ is cyclic or an elementary $2$-group.

\item $\mathsf c(G)=\mathsf D(G)-1$ if and only if $G\cong C_2^{r-1}\oplus C_4$ with $r\ge2$ or $G\cong C_2\oplus C_{2n}$ for some $n\ge2$.
\end{enumerate}
\end{lemma}

\begin{proof}
Proofs can be found in \cite[Chapter 6]{Ge-Gr-Zh26a}.
\end{proof}

It is unknown whether the middle inequality in Part~2 of Lemma~\ref{basic-catenary} can be strict. More on $\mathsf c (G)$ can be found in \cite{Ge-Gr-Sc11a}.
However, even for $C_p\oplus C_p$, with $7 \le p \in \mathbb P$ prime, the exact value of the catenary degree is unknown.
We formulate the main result of this section. 

\begin{theorem}\label{thm:catenary}
For  $G=C_4^3$, we have $\daleth(G)=2+\max \Delta (G)=\mathsf c(G)=7$.
\end{theorem}

We start with the preparations for the proof of Theorem~\ref{thm:catenary}. We fix notation for the rest of this section and set
$G = C_4^3$. 
By Corollary~\ref{cor:numerical-constants}, $\mathsf D(G)=10$ and $\mathsf k(G)=9/4$. By Lemma~\ref{lem:order-four}, every term of a minimal zero-sum sequence of length ten over $G$ has order four. These facts will be used without further mention.
 Lemma~\ref{basic-catenary} implies that $\daleth(G)=2+\max \Delta (G) = \mathsf c(G)\in\{7,8\}$. Thus, it suffices to exclude $\daleth(G)=8$.

\smallskip
Assume to the contrary that $\daleth(G)=8$.
 By  definition of $\daleth(G)$, there exist $U,V\in\A(G)$ with $|V|\le|U|\le\mathsf D(G)=10$ and $\min \big(\Lset(UV)\setminus\{2\} \big)=8$.
Let $W_1\cdot\ldots\cdot W_8$ be any factorization of $UV$ of length eight, with $|W_1|\ge\ldots\ge|W_8|$.
Then
\begin{equation}\label{eq:bad-product}
 UV=W_1\cdot \ldots \cdot W_8,\qquad \Lset(UV)\cap[3,7]=\emptyset.
\end{equation}
Let $m=|\{i\in[1,8]:|W_i|=2\}|$.
For every $i\in[1,8]$, we have $W_i\nmid U$ and $W_i\nmid V$.
Indeed, if $W_i\mid U$, then $W_i=U$ and $V=\prod_{j\ne i}W_j$, a contradiction to $V\in\A(G)$.
Interchanging $U$ and $V$ also excludes $W_i\mid V$.
Thus each $W_i$ contains at least one element from $U$ and one from $V$.
Since $U,V$ are minimal zero-sum sequences and $|V| \le |U|\le\mathsf D(G)=10$, we obtain
\begin{equation}\label{eq:length-range}
 |U|,|V| \in [8, 10] \quad \text{and} \quad 0 \notin \supp(UV) \,.
\end{equation}
The factors $W_1,\ldots,W_{8-m}$ have length at least three, and each of $W_{8-m+1},\ldots,W_8$ is an \emph{opposite pair} $g(-g)$ with one element from $U$ and one from $V$.
Let $S\mid U$ consist of the elements from $U$ in these $m$ pairs.
Then $|S|=m$, $-S\mid V$, and $UV(S(-S))^{-1}=\prod_{i=1}^{8-m}W_i$.
For $i\in[1,8-m]$ there are nontrivial subsequences $A_i\mid U$ and $B_i\mid V$ such that
\begin{equation}\label{eq:blocks}
 U=S\prod_{i=1}^{8-m}A_i,\qquad V=(-S)\prod_{i=1}^{8-m}B_i,\qquad
 W_i=A_iB_i\quad (i\in[1,8-m]).
\end{equation}
\subsection{Opposite pairs and shorter factorizations} \label{Opposite pairs}

\begin{lemma}\label{lem:proper-shortening}
For every nonempty proper subset $I\subsetneq[1,8]$, we have $\min\Lset(\prod_{i\in I}W_i)=|I|$.
\end{lemma}
\begin{proof}
For $I=\{i\}$ the assertion follows from $W_i\in\A(G)$.
If $|I|\ge2$, then $\prod_{i\in I}W_i$ is not minimal, so every factorization of this product has length at least two.
A factorization of length $\ell<|I|$ would yield $8-|I|+\ell\in\Lset(UV)\cap[3,7]$ after adjoining the $W_j$ with $j\notin I$, a contradiction to \eqref{eq:bad-product}.
The factorization $\prod_{i\in I}W_i$ has length $|I|$.
\end{proof}

\begin{lemma} \label{lem:cyclic-multiplicity}
For every $g\in G\setminus\{0\}$, we have $\mathsf v_g(U)+\mathsf v_{-g}(V)\le\ord(g)$.
\end{lemma}

\begin{proof}
By \eqref{eq:bad-product}, $\max\Lset(UV)\ge8$ and $\Lset(UV)\cap[3,\ord(g)]=\emptyset$ for every $g\in G\setminus\{0\}$, 
whence the claim follows from  \cite[Lemma 6.2.6]{Ge-Gr-Zh26a}.
\end{proof}

Since $S\mid U$ and $-S\mid V$, Lemma~\ref{lem:cyclic-multiplicity} yields $2\mathsf v_g(S)\le\mathsf v_g(U)+\mathsf v_{-g}(V)\le\ord(g)\le4$ for every $g\mid S$.
Thus $\mathsf h(S)\le2$.

\begin{lemma}\label{lem:seven-collision}
Let  $X\in\F(G)$ with $\mathsf h(X)\le2$, and
suppose that $\sigma(X_1)=\sigma(X_2)$ implies $X_1=X_2$ for all $X_1,X_2\mid X$.
Let $e_1,\ldots,e_k$ be the distinct elements of multiplicity two in $X$, and let $P=\prod_{i=1}^k e_i^2$, $T=XP^{-1}$, and $H=\langle e_1,\ldots,e_k\rangle$, with $P=1$ and $H=\{0\}$ if $k=0$.
Then $|X|\le6$ and $H=\bigoplus_{i=1}^k\langle e_i\rangle\cong C_4^k$.
If $|X|=6$, then for every $x\in G/H$ there is a unique $T_0\mid T$ with $\sigma(T_0)+H=x$.
\end{lemma}

\begin{proof}
We first study the subgroup $H$.
For each nonempty $I\subseteq[1,k]$, the subsequences $\prod_{i\in I}e_i^2$ and $1$ of $X$ are distinct, whence $\sum_{i\in I}2e_i = \sigma \big( \prod_{i\in I}e_i^2 \big) \ne \sigma (1) = 0$.
Thus $2e_1,\ldots,2e_k$ are independent in $2G$.
If $\sum_{i=1}^k n_i e_i=0$ with $n_1,\ldots,n_k\in\Z$, then $\sum_{i=1}^k n_i(2e_i)=0$, so $2\mid n_i$ for every $i \in [1,k]$.
Since $\sum_{i=1}^k(n_i/2)(2e_i)=0$, independence implies $4\mid n_i$ for every $i \in [1,k]$.
Hence $H=\bigoplus_{i=1}^k\langle e_i\rangle\cong C_4^k$.

We assert that distinct subsequences of $T$ have sums in distinct cosets of $H$.
Indeed, suppose that $T_1,T_2\mid T$ and $\sigma(T_1)-\sigma(T_2)\in H$.
Since $\{0,1,2\}-\{0,1,2\}=[-2,2]$ represents every residue modulo $4$, we have $\Sigma^*(P)-\Sigma^*(P)=H$.
Hence $\sigma(P_1T_1)=\sigma(P_2T_2)$ for some $P_1,P_2\mid P$, and the hypothesis on $X$ implies $P_1T_1=P_2T_2$.
Now $\supp(P)\cap\supp(T)=\emptyset$ implies $T_1=T_2$.

Because $T$ is squarefree, it has $2^{|X|-2k}$ subsequences, and
therefore $2^{|X|-2k}\le |G/H|=2^{6-2k}$. This gives $|X|\le6$.
If $|X|=6$, equality holds, and every coset contains the sum of exactly one subsequence of $T$.
\end{proof}

\begin{lemma}\label{lem:pair-bound}
Let $m$ be the number of opposite pairs in an arbitrary
factorization of $UV$ of length eight, and let $S\mid U$
be the subsequence consisting of the elements from $U$
in these $m$ opposite pairs.
Then $m\in[4,6]$.
Moreover, $\sigma(T_1)\ne\sigma(T_2)$ for all distinct
$T_1,T_2\mid S$.
\end{lemma}

\begin{proof}
The bound $|S|=m\ge4$ follows from $20\ge|UV|\ge2m+3(8-m)=24-m$.

Take a subsequence $S_0\mid S$ with $|S_0|\le 7$. We claim that distinct
subsequences of $S_0$ have distinct sums. 
Assume to the contrary that $\sigma(T_1)=\sigma(T_2)$ for distinct $T_1,T_2\mid S_0$.
After cancelling $\gcd(T_1,T_2)$, we have $\supp(T_1)\cap\supp(T_2)=\emptyset$ and $T_1T_2\mid S_0$.
By \eqref{eq:length-range}, $|S_0|\le7<|U|$, so $S_0$ is zero-sum free and neither $T_1$ nor $T_2$ is trivial.
The nontrivial zero-sum sequence $T_1(-T_2)$ has no zero-sum subsequence of length one or two, since $T_1,-T_2$ are zero-sum free and $\supp(T_1)\cap\supp(T_2)=\emptyset$.
Thus $T_1(-T_2)$ has a minimal zero-sum factor $W$ with $3\le |W|\le7$.
If $W=D_1(-D_2)$ with $D_i\mid T_i$, then $D_1D_2\mid S$ and $W(-W)=(D_1D_2)(-D_1)(-D_2)$.
Replacing the $|W|$ opposite pairs from $D_1D_2$ in \eqref{eq:bad-product} by $W$ and $-W$ yields $10-|W|\in\Lset(UV)\cap[3,7]$, a contradiction.

Assume to the contrary that  $m\ge7$. Then $S$ has a subsequence $S_0$ of length $|S_0|=7$.
Since distinct subsequences of $S_0$ have distinct sums and $\mathsf h(S_0)\le\mathsf h(S)\le2$,
Lemma~\ref{lem:seven-collision} implies $|S_0|\le6$, a contradiction.
Hence $m\le6$, whence the distinct-sum assertion holds for $S_0=S$.
\end{proof}

\begin{definition}\label{def:signed-sequence}
For $R,T\in\F(G)$, the notation $R\mid_{\pm}T$ means that there exist $R_1,R_2\in\F(G)$ such that
\[
 R=R_1(-R_2),\qquad R_1R_2\mid T,
 \qquad \supp(R_1)\cap\supp(R_2)=\emptyset.
\]
In this case, $R$ is called a signed sequence obtained from $T$.
\end{definition}

If $R\mid_{\pm}T$, then $-R\mid_{\pm}T$ and $R(-R)\mid T(-T)$ by Definition~\ref{def:signed-sequence}.
For $R=R_1(-R_2)$ and $T'=T(R_1R_2)^{-1}$ as in Definition~\ref{def:signed-sequence}, we have $T(-T)(R(-R))^{-1}=T'(-T')$, a product of $|T|-|R|$ opposite pairs.
If $\sigma(T_1)\ne\sigma(T_2)$ for distinct $T_1,T_2\mid T$, then
\begin{equation}\label{eq:signed-subsequence-free}
 R\mid_{\pm}T\quad\Longrightarrow\quad R\in\A^*(G).
\end{equation}
Indeed, a zero-sum subsequence of $R=R_1(-R_2)$ has the form $T_1(-T_2)$ with $T_i\mid R_i$ and $\sigma(T_1)=\sigma(T_2)$.
Thus $T_1=T_2$ by hypothesis, and $\supp(R_1)\cap\supp(R_2)=\emptyset$ implies $T_1=T_2=1$.
By Lemma~\ref{lem:pair-bound}, \eqref{eq:signed-subsequence-free} holds for $T=S$.

\begin{lemma}\label{lem:triple-replacement}
Let $W=gT$ be one of $W_1,\ldots,W_{8-m}$ with $|W|=3$.
If $R\mid_\pm S$ and $\sigma(R)=g$, then $|R|\le2$, with $T=-R$ when $|R|=2$.
\end{lemma}
\begin{proof}
We first show that $|X|\le3$ for every $X\in\A(G)$ dividing $S(-S)W$.
The $m$ opposite pairs from $S$ and $W$ form a proper subproduct in \eqref{eq:bad-product}, since $m+1\le7$ by Lemma~\ref{lem:pair-bound}.
By Lemma~\ref{lem:proper-shortening}, every factorization of $S(-S)W$ containing $X$ has at least $m$ further factors, each of length at least two by \eqref{eq:length-range}.
Hence $|X|\le |S(-S)W|-2m=3$.

Since $-R$ is zero-sum free by \eqref{eq:signed-subsequence-free} and $\sigma(R)=g$, the sequence $g(-R)$ is a minimal zero-sum divisor of $S(-S)W$.
Thus $1+|R|\le3$.
If $|R|=2$, then $TR\mid S(-S)W$, $\sigma(TR)=0$, and $|TR|=4$.
Every minimal factor of $TR$ has length two or three, so $TR$ is a product of two opposite pairs.
Since $T$ and $R$ are zero-sum free, each pair has one element from $T$ and one from $R$, whence $T=-R$.
\end{proof}

\subsection{Reduction to maximal length}
\begin{proposition}\label{prop:no-six}
Let $m$ be the number of opposite pairs in an arbitrary
factorization of $UV$ of length eight.
Then $m\in\{4,5\}$, $|U|=10$, and $|V|\in\{9,10\}$.
\end{proposition}

\begin{proof}
By Lemma~\ref{lem:pair-bound}, we have $m\in[4,6]$.
If $m\in\{4,5\}$, then $|UV|\ge24-m\ge19$.
Since $|V|\le|U|\le10$, it follows that $|U|=10$
and $|V|\in\{9,10\}$.

Assume to the contrary that $m=6$. Then the factors of length at least three are $W_1=A_1B_1$ and $W_2=A_2B_2$ by \eqref{eq:blocks}.
Let $e_1,\ldots,e_k$ be the distinct elements of multiplicity two in $S$, and let $P=S(e_1^2\cdot\ldots\cdot e_k^2)^{-1}$.
By Lemma~\ref{lem:pair-bound}, distinct subsequences of $S$ have distinct sums.
Since $|S|=6$ and $\mathsf h(S)\le2$, Lemma~\ref{lem:seven-collision} provides
$P_1\mid P$ such that $-\sigma(A_1)-\sigma(P_1)\in\langle e_1,\ldots,e_k\rangle$.
As each $e_j$ has order four, we can write
$-\sigma(A_1)=\sigma(P_1)+\sum_{j=1}^k c_je_j$ for suitable $c_j\in\{-1,0,1,2\}$.
Form $S'$ from $S$ by replacing $e_j^2$ with
$(-e_j)^2$ whenever $c_j=-1$.
Since $4e_j=0$, we still have $\sigma(S')=\sigma(S)$.
Let
\[
R_1=P_1\prod_{j:\,c_j=-1}(-e_j)\prod_{j:\,c_j>0}e_j^{c_j}.
\]
Then $R_1\mid S'$ and $\sigma(R_1)=-\sigma(A_1)$. Moreover,
$R_2=S'R_1^{-1}$ satisfies $\sigma(R_2)=-\sigma(A_2)$, which follows from
$\sigma(SA_1A_2)=0$. Consequently $R_1,R_2\mid_\pm S$ and
$|R_1|+|R_2|=6$.

For $i\in\{1,2\}$, both $A_iR_i$ and $B_i(-R_i)$ are nontrivial zero-sum sequences, as $\sigma(A_i)=-\sigma(B_i)=-\sigma(R_i)$.
Neither of them contains an opposite pair.
Indeed, $A_i\mid U$ and $B_i\mid V$ are
proper subsequences of minimal zero-sum sequences, whereas $R_i$ and $-R_i$
are zero-sum free by \eqref{eq:signed-subsequence-free}.
If $x\mid R_i$ retains its sign from $S$, then $-x\nmid A_i$ and $x\nmid B_i$, since $x\mid S\mid U$ and $-x\mid -S\mid V$.
If $x=-e_j$ with $c_j=-1$, then $e_j^2\mid S$, and Lemma~\ref{lem:cyclic-multiplicity} implies $\mathsf v_{e_j}(U)=\mathsf v_{-e_j}(V)=2$.
Hence $e_j\nmid A_i$ and $-e_j\nmid B_i$ by \eqref{eq:blocks}.

For $i\in\{1,2\}$ let $l_i\in\Lset(A_iR_i)+\Lset(B_i(-R_i))$.
Since $R_i\mid_\pm S$, adjoining $6-|R_i|$ opposite pairs yields a factorization of $S(-S)W_i$.
This product consists of seven of the original eight factors, so Lemma~\ref{lem:proper-shortening} yields $l_i+6-|R_i|\ge7$.
Each of the $l_i$ factors has length at least three, whence $|W_i|+2|R_i|\ge3l_i\ge3(|R_i|+1)$.
Summing over $i=1,2$ yields $|W_1|+|W_2|\ge12$, whereas $|W_1|+|W_2|=|UV|-12\le8$, a contradiction.
\end{proof}

\begin{proposition}\label{prop:five-packing}
Let $m$ be the number of opposite pairs in an arbitrary
factorization of $UV$ of length eight.
Then $m=4$.	
\end{proposition}

\begin{proof}
By Proposition \ref{prop:no-six}, it suffices to exclude the case $m=5$.
Assume to the contrary that $m=5$.
Since $|W_i|\ge3$ for $i\in[1,3]$ and $|W_1|+|W_2|+|W_3|=|UV|-10\le10$, at least two of $W_1,W_2,W_3$ have length three.
By Proposition~\ref{prop:no-six}, $|U|=10$ and $|V|\in\{9,10\}$.
By Lemma~\ref{lem:order-four}, all elements of $U$, and of $V$ when $|V|=10$, have order four.
If $|V|=9$ and $V$ contains two elements of order two, an eight-element subsequence containing both is zero-sum free and has cross number at least $2/2+6/4=5/2>\mathsf k(G)=9/4$ by Corollary~\ref{cor:numerical-constants}.
Hence $UV$ contains at most one element of order two.
It follows that one of
$W_1,W_2,W_3$, say $W$, has length three and consists entirely of
elements of order four.

Let $W=ab(-a-b)$ and $K=\langle a,b\rangle$.
Since $a,b,a+b$ have order four, $a+2G$ and $b+2G$ are distinct nonzero elements of $G/2G$.
They therefore extend to a basis of $G/2G$, and $a,b$ extend to a basis of $G$, so $|K|=16$.
Set $E=\{\pm a,\pm b,\pm(a+b)\}$.
If $R\mid_\pm S$ and $\sigma(R)\in E$, then $\supp(R)\subseteq E$.
Indeed, after replacing $R$ by $-R$ if necessary, $g=\sigma(R)$ divides $W$, and Lemma~\ref{lem:triple-replacement} implies $R=g$ or $R=-(Wg^{-1})$.

Let $r=|S_E|$.
For each $w\mid W$ we have $|S_{\{w,-w\}}|\le1$.
Indeed, $S\mid U$ contains no opposite pair.
If $e^2\mid S$ for some $e\in\{w,-w\}$, then $\mathsf v_e(U)=\mathsf v_{-e}(V)=2$ by Lemma~\ref{lem:cyclic-multiplicity}, while $-e\nmid U$ and $e\nmid V$ by minimality.
Hence neither $e$ nor $-e$ divides $UV(S(-S))^{-1}$, although $w\mid W\mid UV(S(-S))^{-1}$, a contradiction.
Thus $r\le3$, and $r=3$ would imply $W\mid_\pm S$, a contradiction to \eqref{eq:signed-subsequence-free}.
After relabelling the elements of $W$, we may assume that $S_E\mid_\pm a$ when $r=1$ and that $S_E\mid_\pm ab$ when $r=2$.

For each $g\in \supp ( SS_E^{-1})$,  we set $A_g=\{0,g\}$ if $\mathsf v_g(S)=1$, and $A_g=\langle g\rangle=\{0,g,-g,2g\}$ if $\mathsf v_g(S)=2$.
Let $A=\sum_{g\in\supp(SS_E^{-1})}A_g$.
For $u_g,v_g\in A_g$, the difference $u_g-v_g$ is the sum of a signed subsequence of $g^{\mathsf v_g(S)}$, necessarily nontrivial if $u_g\ne v_g$.
Hence $\sum_g u_g=\sum_g v_g$ with $u_g\ne v_g$ for some $g$ would contradict \eqref{eq:signed-subsequence-free}.
Since $|A_g|=2^{\mathsf v_g(S)}$, we obtain $|A|=2^{|SS_E^{-1}|}=2^{5-r}$.

Let $D=\{\sigma(T):T\mid_\pm S_E\}$, so $0\in D$ and $D=-D$.
We prove that
\[
 (A-A)\cap\bigl(D+(\{0\}\cup E)\bigr)=\{0\}.
\]
Suppose that $0\ne d+w\in A-A$ with $d\in D$ and $w\in\{0\}\cup E$.
The definition of $A$ yields a nontrivial $R\mid_\pm SS_E^{-1}$ with $\sigma(R)=d+w$.
Since $-d\in D$, there exists $T\mid_\pm S_E$ with $\sigma(T)=-d$.
The subsequences $SS_E^{-1}$ and $S_E$ have disjoint supports, and $E=-E$, so
\[
RT\mid_{\pm} S, \qquad
\sigma(RT)=(d+w)-d=w, \qquad
\emptyset\ne\supp(R)\subseteq\supp(RT)\setminus E .
\]
If $w=0$, this contradicts \eqref{eq:signed-subsequence-free}.
If $w\in E$, then Lemma~\ref{lem:triple-replacement}, applied to $RT$ or $-RT$ according as $w$ or $-w$ divides $W$, implies $\supp(RT)\subseteq E$, a contradiction.

If $B\subseteq G$ satisfies $B-B\subseteq D+(\{0\}\cup E)$, then the translates $A+u$ for $u\in B$ are pairwise disjoint, so $|A||B|\le64$.
For $r=0$ the set $B=\{0,a,-b\}$ satisfies $B-B\subseteq\{0\}\cup E$ and $|A||B|=32\cdot3=96$.
For $r=1$ let $B=\{0,a,-b\}+\{0,a\}$.
Since $\{0,a\}-\{0,a\}=\{0,\pm a\}=D$ and $\{0,a,-b\}-\{0,a,-b\}\subseteq\{0\}\cup E$, we have $B-B\subseteq D+(\{0\}\cup E)$.
Since $a,b$ are independent, $|B|=5$ and $|A||B|=16\cdot5=80$.
For $r=2$ let $B=K$.
Since $D=\{0,\pm a\}+\{0,\pm b\}$ and $\{0,\pm g\}+\{0,g\}=\langle g\rangle$ for $g\in\{a,b\}$, we have $B-B=K=D+\{0,a,b,a+b\}\subseteq D+(\{0\}\cup E)$.
In this case $|A||B|=8\cdot16=128$.
All three values contradict $|A||B|\le64$.
\end{proof}

\subsection{Four opposite pairs}

\begin{proof}[Proof of Theorem~\ref{thm:catenary}]
By Proposition~\ref{prop:five-packing}, every length-eight factorization of $UV$ contains exactly four opposite pairs.
Since $20\ge|UV|\ge2\cdot4+3\cdot4=20$, we have $|U|=|V|=10$ and $|W_i|=3$ for $i\in[1,4]$.
Thus $\ord(g)=4$ for every $g\in\supp(UV)$ by Lemma~\ref{lem:order-four}.

We first show that
\begin{equation}\label{eq:four-triple-bound}
 T\in\A(G),\quad T\mid UVW_i^{-1},\quad i\in[1,4]\qquad\Longrightarrow\qquad |T|\le3 .
\end{equation}
Assume to the contrary that there are $i \in [1,4]$ and  $T \in \mathcal A (G)$ with $|T| \ge 4$ that divides $X :=UVW_i^{-1}$.
Since $|X|=17$ and $0\notin\supp(X)$, a factorization of $X$ containing $T$ has at most $1+\lfloor(17-4)/2\rfloor=7$ factors and at least seven by Lemma~\ref{lem:proper-shortening}.
Adjoining $W_i$ yields a length-eight factorization of $UV$ containing $T$, whereas each factor in every such factorization has length two or three, a contradiction.

Exactly two of $A_1,\ldots,A_4$ have length one, since $|A_i|\in\{1,2\}$ and $\sum_{i=1}^4|A_i|=|U|-|S|=6$ by \eqref{eq:blocks}.
After relabelling the four triples, let $A_1=a$, $B_1=bc$, $A_2=d$, and $B_2=ef$, so that $W_1=abc$ and $W_2=def$.
For each $x\mid U$, the sequence $Ux^{-1}$ is zero-sum free of length $\mathsf D(G)-1=9$ and satisfies $\Sigma^*(Ux^{-1})=G$.
Indeed, for $g\in G\setminus\{0\}$ the sequence $Ux^{-1}(-g)$ has length $\mathsf D(G)$ and therefore has a nontrivial zero-sum subsequence.
Such a subsequence must contain $-g$, so $\sigma(T)=g$ for some $T\mid Ux^{-1}$.

We next show that $\supp(U)\cap\supp(V(ef)^{-1})=\emptyset$.
Assume to the contrary that $g\in\supp(U)\cap\supp(V(ef)^{-1})$.
Since $\Sigma^*(Ud^{-1})=G$, there exists $R\mid Ud^{-1}$ with $\sigma(R)=-g$.
Then $gR\mid UVW_2^{-1}$ is minimal zero-sum because $R$ is zero-sum free.
By \eqref{eq:four-triple-bound} with $i=2$, we have $|R|\le2$.
If $g\nmid R$, then $gR$ is a nontrivial proper zero-sum subsequence of $U$, a contradiction.
If $g\mid R$, then either $R=g$ and $2g=0$, or $R=g(-2g)$ and $-2g\mid U$.
Both alternatives contradict $\ord(h)=4$ for all $h\in\supp(U)$.

Finally, $\Sigma^*(Ua^{-1})=G$ yields $P\mid Ua^{-1}$ with $\sigma(P)=b$.
Let $Q=U(aP)^{-1}$.
Since $a+b+c=0$, we have $\sigma(Q)=c$, and $P,Q$ are both nontrivial.
By \eqref{eq:blocks}, $ad=A_1A_2\mid U$, so $d\mid Ua^{-1}=PQ$.
Interchanging $(P,b)$ and $(Q,c)$ if necessary, we may assume that $d\mid Q$.
Then $aP\mid Ud^{-1}$ is zero-sum free and $\sigma(aP)=-c$, so $aPc$ is minimal zero-sum.
Since $bc\mid V(ef)^{-1}$ by \eqref{eq:blocks}, we have $aPc\mid UVW_2^{-1}$.
By \eqref{eq:four-triple-bound} with $i=2$, $|P|+2\le3$, whence $P=b$.
Now $b\in\supp(U)\cap\supp(V(ef)^{-1})$, a contradiction.
\end{proof}

\smallskip
\section{Length sets with maximal elasticity in \texorpdfstring{$\mathcal B(C_4^3)$}{B(C4 cubed)}} \label{sec:max-elasticity}
\smallskip

In this section we study length sets  with maximal elasticity. 
For an overview of this topic, we refer to \cite[Section 7.6]{Ge-Gr-Zh26a}, and for recent results see \cite{Ya26a, Oh-Ya27a}. The main result is Theorem \ref{5.6}. To gather the required concepts,
let $H$ be an atomic monoid and suppose that all length sets are finite. For $k \in \N$, the {\it unions of length sets} $\mathcal U_k (H)$ are defined as
\[
\mathcal U_k (H) = \bigcup_{L \in \mathcal L (H), k \in L} \ L \quad \subseteq \ \N_0 , \quad \text{provided that $H \ne H^{\times}$}
\]
and, for technical convenience, as $\mathcal U_k (H) = \{k\}$ in case $H = H^{\times}$. Then $\rho_k (H) = \sup \mathcal U_k (H)$ denotes the {\it $k$-th elasticity} of $H$, and
\[
\rho (H) = \sup \{ \rho (L) \colon L \in \mathcal L (H) \} = \lim_{k \to \infty} \rho_k (H)/k
\]
is the {\it elasticity} of $H$. 
Let $\Delta_{\rho} (H)$ denote the set of all $d \in \N$ with the following property:
\begin{itemize}
\item[] For every $k \in \N$, there is $L_k \in \mathcal L (H)$ which is an AAP with difference $d$, length $\ell \ge k$, and $\rho (L_k)=\rho (H)$.
\end{itemize}
If $G$ is a finite abelian group, then we set - as usual - $\rho_k (G) = \rho_k \big( \mathcal B (G) \big)$, $\rho (G) = \rho \big( \mathcal B (G) \big)$, and $\Delta_{\rho} (G) = \Delta_{\rho} \big( \mathcal B (G) \big)$.

\begin{lemma} \label{5.1}
Let $G$ be a finite abelian group with $|G| \ge 3$.
\begin{enumerate}
\item We have $\rho(G)=\mathsf D(G)/2$ and $\rho_{2k}(G)=k\mathsf D(G)$ for every $k\in\N$.

\item If $G = C_{p^s}^r$ with $r \ge 2$, $s \ge 1$, and $p$ a prime,  then $\rho_{2k+1} (G) = k\mathsf D (G) + \lfloor \mathsf D (G)/2 \rfloor$ for  all $k \in \N$.

\item If $G=C_{p^s}^r$ with $r \ge 2$, $s \ge 1$, and $p$ a prime with $p^s \ge 3$, then $\Delta_{\rho} (G)= \{1\}$.
\end{enumerate}
\end{lemma}

\begin{proof}
For Parts~1 and~2 see \cite[Chapter 5]{Ge-Gr-Zh26a}.
Part~3 follows from \cite[Theorem 7.6.14]{Ge-Gr-Zh26a}.
\end{proof}

\begin{lemma} \label{5.2}
Let $G$ be a finite abelian group with $|G| \ge 3$.
\begin{enumerate}
\item If $\Delta_\rho(G)=\{1\}$, then there is an $M\in\N_0$ such that every $L\in\mathcal L(G)$ with $\rho(L)=\rho(G)$ is an AAP with difference $1$ and bound $M$.
    
\item If $G$ is non-cyclic and $\mathsf D(G)=\mathsf D^*(G)$ (see \eqref{basic-Davenport}), then there is an $A^*\in\mathcal B(G)$ such that for every $A\in\mathcal B(G)$ with $\rho(\mathsf L(A))=\rho(G)$, the set $\mathsf L(A^*A)$ is an interval with $\rho(\mathsf L(A^*A))=\rho(G)$.
\end{enumerate}    
\end{lemma}

\begin{proof}
Part~1 follows from \cite[Theorem 7.6.7]{Ge-Gr-Zh26a}.
Under the hypotheses of Part~2, there exist $V,W\in\mathcal A_{\max}(G)$ and $g,h\in G$ with $gh\mid V$ and $(g+h)\mid W$ by \cite[Theorem 4.2(b)]{Ya26a}.
Thus \cite[Theorem 1.1]{Ya26a} with $H=\mathcal B(G)$ yields an element $A^*$ with the given property.
\end{proof}

\begin{lemma} \label{5.3}
Let $G=C_4^3$ and let $U\in\mathcal A_{\max}(G)$ be nonstandard in the sense of Theorem~\ref{thm:main}.
Then $\mathsf L \big((-U)U \big)=[2,10]$.
\end{lemma}

\begin{proof}
Let $(e_1,e_2,e_3)$ be a basis of $G$.
In forms \textup{(ii)} and \textup{(iii)} of Theorem~\ref{thm:main}, let $a,b,c,d$ denote the four elements following $e_1^2e_2^2e_3^2$, in the order displayed there.
In forms \textup{(iv)} and \textup{(v)}, let $a,b,c,d,e$ denote the five elements following $e_1^2e_2^2e_3$ in the displayed order.

We first relate lengths of minimal factors of $(-U)U$ to factorization lengths.
By Lemma~\ref{lem:order-four}, every element of $\supp \big((-U)U \big)$ has order four.
Let $W \in \mathcal A (G)$ with $|W| \ge 3$ and suppose that $W$ divides $(-U)U$. Then $W$ contains no opposite pair.
Since $\mathsf v_g \big((-U)U \big)=\mathsf v_{-g} \big((-U)U \big)$ for every $g \in G$, it follows that  $W(-W)\mid(-U)U$.
Then $(-U)U (-W)^{-1} W^{-1}$ consists of $10-|W|$ opposite pairs, so $12-|W|\in\mathsf L \big((-U)U \big)$.
If $Tg\mid U$ and $\sigma(T)=g$, then $T(-g)$ is minimal zero-sum, since $T$ is zero-sum free.
Thus $11-|T|\in\mathsf L \big((-U)U \big)$ whenever $Tg\mid U$, $\sigma(T)=g$, and $|T|\ge2$.

The following decompositions yield $3\in\mathsf L \big((-U)U \big)$.
\begin{align*}
\textup{(ii), (iii)}\quad
(-U)U &=
\bigl(e_1^2e_3^2ab(-e_2)\bigr)
\bigl(d(-e_1)^2(-e_2)(-e_3)^2(-c)\bigr)
\bigl(e_2^2c(-a)(-b)(-d)\bigr),\\
\textup{(iv)}\quad
(-U)U &=
\bigl(e_2^2e_3abc(-e_1)\bigr)
\bigl(d(-e_1)(-e_2)^2(-e_3)(-a)(-e)\bigr)
\bigl(e_1^2e(-b)(-c)(-d)\bigr),\\
\textup{(v)}\quad
(-U)U &=
\bigl(e_1^2e_2^2bc(-e_3)\bigr)
\bigl(e(-e_1)^2(-e_2)^2(-a)(-d)\bigr)
\bigl(e_3ad(-b)(-c)(-e)\bigr).
\end{align*}
The first factor and the negative of the second factor have the forms $T(-g)$ and $T'(-h)$, where $(g,h)=(e_2,d)$ in forms \textup{(ii), (iii)}, $(g,h)=(e_1,d)$ in form \textup{(iv)}, and $(g,h)=(e_3,e)$ in form \textup{(v)}.
In each row $Tg,T'h\mid U$, $\sigma(T)=g$, and $\sigma(T')=h$ by Theorem~\ref{thm:main}, so both factors are minimal zero-sum.

Let $V$ be the third factor in each decomposition, so $\sigma(V)=0$.
Let $\pi_i$ be the projection onto $\langle e_i\rangle$ with kernel $\langle e_j:j\ne i\rangle$ for $i\in[1,3]$.
\[
\begin{array}{|c|c|c|c|}\hline
 \text{Form}&\pi& \pi((V_{\ker \pi})^{-1}V)&V_{\ker\pi}\\ \hline
 \textup{(ii)} &\pi_3&(2e_3)e_3^2&e_2^2(-a)\\ \hline
 \textup{(iii)}&\pi_3&(2e_3)(-e_3)^2&e_2^2(-b)\\ \hline
 \textup{(iv)} &\pi_3&(-e_3)^4&e_1^2\\ \hline
 \textup{(v)}  &\pi_1&(-e_1)^4&e_3a\\ \hline
\end{array}
\]
In each row $\pi((V_{\ker\pi})^{-1}V)$ is minimal zero-sum, and $V_{\ker\pi}$ is zero-sum free since $a\notin\langle e_2\rangle$ in \textup{(ii)}, $b\notin\langle e_2\rangle$ in \textup{(iii)}, $\ord(e_1)=4$ in \textup{(iv)}, and $e_3+a=2e_3+2e_2\ne0$ in \textup{(v)}.

If $T$ were a proper nontrivial zero-sum subsequence of $V$, then $T^{-1}V$
would also be nontrivial and zero-sum, since $\sigma(V)=0$.
Since $V_{\ker\pi}$ is zero-sum free, both $T$ and $T^{-1}V$ contain an
element outside $\ker\pi$.
The nonzero terms in their respective projections would therefore form two
nontrivial zero-sum sequences whose product is $\pi((V_{\ker\pi})^{-1}V)$,
contrary to its minimality.

Thus $V$ is minimal, and each decomposition has three minimal factors of lengths $7,7,6$.
The factors of lengths $7$ and $6$ also yield $5,6\in\mathsf L \big((-U)U \big)$ by the formula $12-|W|$.

For lengths $9,8,7$ in forms \textup{(ii)} and \textup{(iii)}, we have $\sigma(cd)=e_2$, $\sigma(abc)=d$, and $\sigma(e_2e_3^2a)=b$.
In form \textup{(iv)}, we have $\sigma(e_1a)=c$, $\sigma(ade)=c$, and $\sigma(e_2abe)=c$.
In form \textup{(v)}, we have $\sigma(e_3c)=e_1$, $\sigma(e_2e_3e)=e_1$, and $\sigma(e_2^2ac)=e_1$.
In each form the three subsequences $T$ in these identities have lengths $2,3,4$ in order and satisfy $Tg\mid U$ for $g=\sigma(T)$.
Hence $\{7,8,9\}\subseteq\mathsf L \big((-U)U \big)$ by the formula $11-|T|$.

For length $4$ it suffices to find $gP\mid U$ with $|P|=2$ and $\sigma(P)=2g$.
Indeed, $T=U(gP)^{-1}$ then satisfies $|T|=7$ and $\sigma(T)=-3g=g$.
In forms \textup{(ii)} and \textup{(iii)}, $(P,g)=(e_1^2,a)$ satisfies $2a=2e_1$.
In form \textup{(iv)}, $(P,g)=(e_3a,c)$ satisfies $e_3+a=2c$, and in form \textup{(v)}, $(P,g)=(e_1^2,b)$ satisfies $2b=2e_1$.
Thus $11-|T|=4\in\mathsf L \big((-U)U \big)$ in all four forms.
The two factors $-U,U$ and the ten opposite pairs yield $2,10\in\mathsf L \big((-U)U \big)$.
Since $|(-U)U|=20$ and every minimal factor of $(-U)U$ has length in $[2,10]$, we conclude that $\mathsf L \big((-U)U \big)=[2,10]$.
\end{proof}

Let $G=C_4^3$ and let $A\in\mathcal B(G)$ such that $\mathsf L (A)$ has maximal elasticity. We start with a simple observation which will be used without further mention. 
If $m=\min \mathsf L (A)$, then $\max \mathsf L (A) = \rho (G)\min \mathsf L (A) = 5m$, and there are $U_1, \ldots, U_m, V_1, \ldots, V_{5m} \in \mathcal A (G)$ such that
\[ 
U_1 \cdot \ldots \cdot U_m = A = V_1 \cdot \ldots \cdot V_{5m} \,,
\]
whence $\sum_{i=1}^m |U_i|=|A|=\sum_{j=1}^{5m}|V_j|$. 
This implies that $0 \nmid A$, $|U_i|=10$ for all $i \in [1,m]$, and $|V_j|=2$ for all $j \in [1, 5m]$.
In particular, $A=-A$, and $\ord(g)=4$ for every $g\in\supp(A)$ by Lemma~\ref{lem:order-four}.

\begin{lemma} \label{5.4}
Let $G=C_4^3$ and let $A\in\mathcal B(G)$ with $\rho(\mathsf L(A))=\rho(G)=5$.
Then $\max\mathsf L(A)-1\in\mathsf L(A)$ if and only if there are $g_1,g_2\in G$ such that  $g_1,g_2,g_1+g_2\in\supp(A)$.
\end{lemma}

\begin{proof}
Let $A = V_1 \cdot \ldots \cdot V_{\ell}$ with $\ell=\max\mathsf L(A)$, $V_1, \ldots , V_{\ell} \in \mathcal A (G)$,  and suppose that $g_1,g_2,g_3 = g_1+g_2\in\supp(A)$. By the previous considerations, we may suppose, after renumbering if necessary, that $g_i \mid V_i$ for $i \in [1,3]$. Then $V_1V_2V_3=(-W)W$ with 
 $W=g_1g_2(-g_1-g_2)$ whence $\ell-1\in\mathsf L(A)$.

Conversely, let $A=V_1\cdot\ldots\cdot V_{\ell-1}$ with $V_i\in\mathcal A(G)$ and $|V_1|\ge\ldots\ge|V_{\ell-1}|$.
Since $\sum_{i=1}^{\ell-1}(|V_i|-2)=|A|-2(\ell-1)=2$, either $|V_1|=|V_2|=3$ or $|V_1|=4$ and $|V_i|=2$ for all $i \in [2, \ell-1]$.
In the first case, we have $V_1=g_1g_2(-g_1-g_2)$, and then  $A=-A$ implies that $g_1,g_2, g_1+g_2 \in \supp (A)$.
In the second case $V_i=-V_i$ for every $i\in [2, \ell-1]$, whence $A=-A$ implies $V_1=-V_1$.
Since every element of $V_1$ has order four, this is a  contradiction to  $V_1 \in \mathcal A (G)$.
\end{proof}

\begin{lemma} \label{5.5}
Let $G=C_4^3$.
Then there are standard $U_1,U_2,U_3\in\mathcal A_{\max}(G)$ such that
\[
\begin{aligned}
\mathsf L \big((-U_1)U_1 \big)&=[2,8]\cup\{10\}, & \mathsf L \big((-U_2)U_2 \big)&=[2,10], &
\mathsf L \big((-U_3)U_3 \big)&=\{2,4,6,8,10\}.
\end{aligned}
\]
\end{lemma}

\begin{proof}
For the first two examples let $(a,b,c)$ be a basis of $G$, let $x=b+2a$, $y=b-a$, and let $S=a^3b^2xy$.
By Lemma~\ref{lem:rank-two}, $S$ is a minimal zero-sum sequence.
For $h\in\{x,y\}$, let $U(h)=Sh^{-1}c^3(c+h)$, and set $U_1=U(y)$ and $U_2=U(x)$.
The replacement of $h$ by $c^3(c+h)$ has the form in Theorem~\ref{thm:main}\textup{(i)}, so $U_1$ and $U_2$ are standard.

We construct factorizations of $(-S)S$ of each length $\ell\in[2,6]$ in which $x$ and $-x$ belong to distinct factors and $y$ and $-y$ belong to distinct factors.
The two factors $S,-S$ have this property.
Since $y=x+a$, both $(-a)^3x(-y)$ and $ax(-y)$ have sum zero.
Modulo $\langle a\rangle$, a zero-sum subsequence of either sequence must contain both $x,-y$ or neither, and the remaining power of $a$ or $-a$ is zero-sum free.
Thus both sequences are minimal, and for either sequence $W$, the factors $W,-W$ and the remaining opposite pairs yield length $2+7-|W|$.
For lengths three and five we have
\[
\begin{aligned}
 (-S)S
 &=\bigl((-a)^3(-b)y\bigr)\bigl(ab^2(-x)(-y)\bigr)
       \bigl(a^2(-b)x\bigr)\\
 &=\bigl((-a)^2b(-x)\bigr)\bigl(a(-b)y\bigr)
       \bigl(ax(-y)\bigr)\bigl(a(-a)\bigr)\bigl(b(-b)\bigr).
\end{aligned}
\]
Each displayed factor has sum zero since $x=b+2a$ and $y=b-a$.
In each factor other than $ab^2(-x)(-y)$ and the opposite pairs, the two elements outside $\langle a\rangle$ sum to zero modulo $\langle a\rangle$, and the subsequence in $\langle a\rangle$ is zero-sum free.
Thus each such factor is minimal.
In $ab^2(-x)(-y)$ a nontrivial proper zero-sum subsequence would have to contain one $b$ and one of $-x,-y$, with or without $a$.
This is excluded by $\{b-x,b-y,a+b-x,a+b-y\}=\{a,2a,3a\}$.

For $h\in\{x,y\}$ and $\ell\in[2,6]$, the factorizations just constructed yield $\ell,\ell+2\in\mathsf L \big((-U(h))U(h) \big)$.
In the factor containing $h$, replace $h$ by $c^3(c+h)$, and in the distinct factor containing $-h$, replace $-h$ by $(-c)^3(-c-h)$.
Modulo $\langle a,b\rangle$, the four new elements in either factor have minimal zero-sum projection.
Hence a nontrivial zero-sum subsequence must contain all four, since the other elements form a proper subsequence of the original minimal factor.
Contracting the four elements to $h$ or $-h$ then yields the whole original factor by minimality, so the factorization length is $\ell$.
For length $\ell+2$, the replacements are $(-c)(c+h)$ and $c(-c-h)$.
Each replacement also has minimal zero-sum projection modulo $\langle a,b\rangle$, and the remaining two opposite pairs account for the increase in length from $\ell$ to $\ell+2$.
Consequently $[2,8]\cup\{10\}\subseteq\mathsf L \big((-U(h))U(h) \big)$, where length ten comes from the ten opposite pairs.
Since $\rho(G)=5$, we have $\min\mathsf L \big((-U(h))U(h) \big)=2$ and $\max\mathsf L \big((-U(h))U(h) \big)=10$.

For $U_2$, we have $a,y,b\in\supp \big((-U_2)U_2 \big)$ and $a+y=b$, so $9\in\mathsf L \big((-U_2)U_2 \big)$ by Lemma~\ref{5.4}.
For $U_1$, the homomorphism $G\to C_2$ sending $a,b,c$ to the nonzero element has the same value on $x=b+2a$ and $c+y=c+b-a$, and hence on the entire support of $(-U_1)U_1$.
Thus the sum of any two elements of this support lies outside it. Lemma~\ref{5.4} excludes length nine.

For the third example let $(e_1,e_2,e_3)$ be a basis of $G$, let $e_0=e_1+e_2+e_3$, and let $U_3=e_1^3e_2^3e_3^3e_0$.
Then  $U_3 \in \mathcal A_{\max} (G)$ is standard, since it is obtained from $e_1^3e_2^3(e_1+e_2)$ by replacing $e_1+e_2$ by $e_3^3e_0$.
We determine $\mathsf L \big((-U_3)U_3 \big)$ by considering the factors containing $e_0$ and $-e_0$.
If $W\in\mathcal A(G)$ divides $(-U_3)U_3$ and $\supp(W)\subseteq\{\pm e_1,\pm e_2,\pm e_3\}$, then $W$ is an opposite pair, since each signed basis element has multiplicity at most three and the three basis directions form a direct sum.
If $e_0$ and $-e_0$ belong to the same factor, that factor is $e_0(-e_0)$ and the factorization has length $10$.
Otherwise, projection onto $\langle e_i\rangle$ with the other two basis elements in the kernel shows that the factor containing $e_0$ contains either one copy of $-e_i$ or three copies of $e_i$, for each $i\in[1,3]$.
Thus this factor is $W_I=e_0\prod_{i\in I}e_i^3\prod_{i\in[1,3]\setminus I}(-e_i)$ for some $I\subseteq[1,3]$.
The factor containing $-e_0$ must be $-W_I$, since any other choice in direction $e_i$ would require four elements of one sign.
Conversely, for every $I\subseteq[1,3]$ the sequence $W_Ie_0^{-1}$ is zero-sum free with sum $-e_0$, so $W_I$ is minimal zero-sum.
Since $|W_I|=4+2|I|$, the two factors $W_I,-W_I$ and the remaining $6-2|I|$ opposite pairs yield length $8-2|I|$.
Thus $\mathsf L \big((-U_3)U_3 \big)=\{2,4,6,8,10\}$.
\end{proof}

Lemma~\ref{5.3} determines $\mathsf L \big( (-U)U \big)$ for all four nonstandard forms given in Theorem~\ref{thm:main}.
We now use these length sets and the standard examples of Lemma~\ref{5.5} to study long length sets with maximal elasticity. Let us compare Theorem \ref{5.6} with Lemma \ref{5.2}.2. The proof of Lemma \ref{5.2}.2 does not give any information on $A^*$, and so far there is no information on $A^*$ for any finite abelian group $G$, apart from trivial cases. Part 3 of Theorem \ref{5.6} provides a variety of zero-sum sequences $A^*$ with $\min \mathsf L (A^*)=2$ satisfying the required property, and shows that $\min \mathsf L (A^*)=2$ is best possible.

\begin{theorem} \label{5.6}
Let $G = C_4^3$. 
\begin{enumerate}
\item Let $k\in\N$, let $U_1,\ldots,U_k\in\mathcal A_{\max}(G)$, and let $A=\prod_{i=1}^k\bigl((-U_i)U_i\bigr)$.
Then $\min\mathsf L(A)=2k$, $\max\mathsf L(A)=10k$, and $\rho(\mathsf L(A))=\rho(G)=5$.
If $U_i$ is nonstandard for some $i\in[1,k]$, then $\mathsf L(A)=[2k,10k]$.

\item There are standard $U_1, U_2 \in \mathcal A_{\max} (G)$ such that, for every $k\in\N$,
\[
\mathsf L\big((-U_1)^k U_1^k \big)=[2k,10k-2]\cup\{10k\}
\quad\text{and}\quad
\mathsf L\big( (-U_2)^k U_2^k\big)=[2k,10k].
\]

\item Let $U\in\mathcal A_{\max}(G)$ with $[2,8]\subseteq\mathsf L \big( (-U)U \big)$, let $B\in\mathcal B(G)$ have maximal elasticity, and let $m=2+\min\mathsf L(B)$.
Then
\[
 [m,5m-2]\cup\{5m\}\ \subseteq\ \mathsf L \big( (-U)UB \big)\ \subseteq\ [m,5m].
\]
Moreover, $5m-1\in\mathsf L \big( (-U)UB \big)$ if and only if $g,h,g+h\in\supp \big( (-U)UB \big )$ for some $g,h\in G$.
The sequence $A^*=(-U)U$ has the property in Part~2 of Lemma~\ref{5.2} if and only if $9\in\mathsf L \big( (-U)U \big)$. Moreover, if $A' \in \mathcal B (G)$ has the property in Part~2 of Lemma~\ref{5.2}, then $\min \mathsf L (A') \ge 2$.
\end{enumerate}
\end{theorem}

\begin{proof}
In all arguments we use that $\rho (G)=5$ by Lemma \ref{5.1} and that $\max \Delta (G) = 5$ by Theorem \ref{thm:catenary}.

1. Each $(-U_i)U_i$ factors into two length-ten sequences and into ten minimal zero-sum sequences of length two.
Hence $2k,10k\in\mathsf L(A)$, and $\rho(G)=5$ forces $\min\mathsf L(A)=2k$ and $\max\mathsf L(A)=10k$.

If $U_i$ is nonstandard for some $i\in[1,k]$, say $i=1$, then, by Lemma \ref{5.3}, it follows that
\[
[2k,10k] = [2,10] + \sum_{i=2}^k \mathsf L \big( (-U_i)U_i \big) \subseteq \mathsf L (A) \subseteq [2k, 10k] \,.
\]

2. Let $U_1,U_2$ be the sequences in Lemma~\ref{5.5}. Since $\mathsf L \big( (-U_2)U_2 \big) = [2,10]$, we argue as in Part 1 to obtain that $\mathsf L\big( (-U_2)^kU_2^k\big)=[2k,10k]$. Since $\mathsf L \big( (-U_1)U_1 \big) = [2,8] \cup \{10\}$, we infer that
\[
 [2k,10k-2] \cup \{10k\} \subseteq \mathsf L \big( (-U_1)U_1 \big) + \ldots + \mathsf L \big( (-U_1)U_1 \big) \subseteq 
 \mathsf L\big( (-U_1)^kU_1^k \big) \subseteq [2k,10k] \,.
\]
Since $\supp \big( (-U_1)^kU_1^k  \big)  = \supp \big( (-U_1)U_1 \big)$ and $9 \notin \mathsf L \big( (-U_1)U_1 \big)$, Lemma~\ref{5.4} yields $10k-1\notin\mathsf L \big( (-U_1)^kU_1^k \big)$.

3. Since $\{2,10\}\subseteq\mathsf L \big( (-U)U \big)$ and $\max\mathsf L(B)=5\min\mathsf L(B)$, we have $\{m,5m\} \subseteq \mathsf L \big( (-U)UB \big)$ with
 $\min\mathsf L \big( (-U)UB \big)=m$ and $\max\mathsf L \big( (-U)UB \big)=5m$. The intervals $[\ell+2,\ell+8]$ for $\ell\in\mathsf L(B)$ cover $[m,5m-2]$, whence
\[
[m,5m-2] \cup \{5m\} \subseteq \big([2,8] \cup \{10\}\big) +\mathsf L(B)\subseteq \mathsf L \big( (-U)UB \big) \subseteq [m,5m] \,.
\]
Since $(-U)UB$ has maximal elasticity, Lemma~\ref{5.4} yields the criterion for $5m-1\in\mathsf L \big( (-U)UB \big)$.

If $9\in\mathsf L \big( (-U)U \big)$, then $5m-1=9+\max\mathsf L(B)\in\mathsf L \big( (-U)UB \big)$, so $\mathsf L \big( (-U)UB \big)=[m,5m]$.
Conversely, suppose that $A^*=(-U)U$ has the property in Part~2 of Lemma~\ref{5.2}. For $C=(-U)U$, Part~1 shows that $C$ has maximal elasticity and that $\min\mathsf L(C^2)=4$ and $\max\mathsf L(C^2)=20$.
By the property of $A^*$, $\mathsf L(C^2)=[4,20]$, so $19\in\mathsf L(C^2)$.
Since $\supp(C^2)=\supp(C)$ and $\max\mathsf L(C)=10$, Lemma~\ref{5.4} applied to $C^2$ and $C$ yields $9\in\mathsf L(C)$.

Let $A' \in \mathcal B (G)$ and suppose that for every $A\in\mathcal B(G)$ with $\rho(\mathsf L(A))=\rho(G)$, the set $\mathsf L(A'A)$ is an interval with $\rho(\mathsf L(A'A))=\rho(G)$. If $\min \mathsf L (A')=0$, then $A' = 1_{\mathcal B (G)}$ and Part~2 shows that $1_{\mathcal B (G)}$ does not have the required property. Assume to the contrary that  $\min \mathsf L (A')=1$. Then $A' \in \mathcal A (G)$. Let $A \in \mathcal B (G)$ with $\rho(\mathsf L(A))=\rho(G)$. Then $\rho(\mathsf L(A'A))=\rho(G)$ implies that $A' \in \mathcal A_{\max} (G)$. Then $A:= (-A')A'$ satisfies $\rho(\mathsf L(A))=\rho(G)$, but $\rho \big( \mathsf L (A' (-A')A')  \big)$ does not have maximal elasticity, a contradiction.
\end{proof}

\smallskip
\section{Transfer Krull monoids over \texorpdfstring{$C_4^3$}{C4 cubed}} \label{sec:arithmetic}
\smallskip

In the last section, we show how the combinatorial results from Sections \ref{sec:new-lemmas} to \ref{sec:max-elasticity} generalize to a large class of monoids and domains, and their arithmetic is the main motivation for our investigations. We start with the concept of transfer homomorphisms (details and proofs can be found in \cite{Ge-HK06a, Ge-Gr-Zh26a}).

Let $H$ and $B$ be atomic monoids.
A homomorphism $\theta:H\to B$ is a \emph{transfer homomorphism} if it satisfies the following two conditions.
\begin{enumerate}
\item[\textbf{(T1)}] $B=\theta(H)B^\times$ and $\theta^{-1}(B^\times)=H^\times$.

\item[\textbf{(T2)}] If $u\in H$ and $\theta(u)=bc$ with $b,c\in B$, then there exist $v,w\in H$ such that $u=vw$, $\theta(v)\in bB^\times$, and $\theta(w)\in cB^\times$.
\end{enumerate}
Suppose that $\theta$ is a transfer homomorphism.
For every $u\in H$, conditions \textup{(T1)} and \textup{(T2)} imply $u\in\mathcal A(H)$ if and only if $\theta(u)\in\mathcal A(B)$.
For each $a\in H$, every factorization of $\theta(a)$ lifts, up to units, to a factorization of $a$ of the same length.
Since $B=\theta(H)B^\times$, we obtain
\begin{equation} \label{transfer-basic}
\mathsf L_H(a)=\mathsf L_B(\theta(a))\quad\text{for all }a\in H,\qquad \mathcal L(H)=\mathcal L(B).
\end{equation}
The induced homomorphism $\overline\theta:\mathsf Z(H)\to\mathsf Z(B)$ is determined by $\overline\theta(uH^\times)=\theta(u)B^\times$ for $u\in\mathcal A(H)$.
For $a\in H$, let $\mathsf c(a,\theta)$ be the least $N\in\N_0$ such that any two $z,z'\in\mathsf Z_H(a)$ with $\overline\theta(z)=\overline\theta(z')$ can be joined by an $N$-chain in $\mathsf Z_H(a)\cap\overline\theta^{-1}(\overline\theta(z))$, with $\mathsf c(a,\theta)=\infty$ if no such $N$ exists.
The \emph{catenary degree in the fibers} is defined as 
\[
\mathsf c(H,\theta)=\sup\{\mathsf c(a,\theta):a\in H\} \,,
\]
and if $B$ is cancellative, then
\begin{equation} \label{transfer-catenary}
\mathsf c (B) \le \mathsf c (H) \le \max \{\mathsf c (B), \mathsf c (H, \theta) \} \,.
\end{equation}

\begin{lemma} \label{transfer-Krull}
Let $H$ be a Krull monoid with class group $G$, and let $G_0\subseteq G$ be the set of classes containing prime divisors.
Then there is a transfer homomorphism $\boldsymbol\beta:H\to\mathcal B(G_0)$ with $\mathsf c(H,\boldsymbol\beta)\le2$.
\end{lemma}
\begin{proof}
See \cite[Theorem 3.4.10(1)]{Ge-HK06a}.
\end{proof}

An atomic monoid or an atomic domain $H$ is said to be {\it transfer Krull} if it satisfies one of the following equivalent conditions.
\begin{enumerate}
\item[(a)] There exists a Krull monoid $B$ and a transfer homomorphism $\theta \colon H \to B$.

\item[(b)] There exists an abelian group $G$, a subset $G_0 \subseteq G$, and a transfer homomorphism $\theta \colon H \to \mathcal B (G_0)$.
\end{enumerate}
In (a), composing $\theta$ with the transfer homomorphism of Lemma~\ref{transfer-Krull} for $B$ yields (b), since a composition of transfer homomorphisms satisfies \textup{(T1)} and \textup{(T2)}.
Conversely, $\mathcal B(G_0)$ is Krull, so (b) implies (a).
If there is a transfer homomorphism $H\to\mathcal B(G_0)$, then $H$ is called \emph{transfer Krull over $G_0$}.
In particular, a Krull monoid with class group $G$ and prime divisors in every class is transfer Krull over $G$ by Lemma~\ref{transfer-Krull}.

Extended lists of Krull monoids, Krull domains, and transfer Krull monoids that are not Krull can be found in  \cite[Chapter 1]{Ge-Gr-Zh26a}, whence we just give a brief survey. In addition to the classic examples from number theory (holomorphy domains in global fields, \cite[Chapter 5]{HK22a}), we mention 
 Krull monoid algebras (they have infinitely many  prime divisors in every class by \cite{Fa-Wi22b}),  and non-principal orders in Dedekind domains with torsion class groups (a characterization when they are  transfer Krull is given in \cite{Ra26a}).
For related results on maximal orders $\mathcal O$ in central simple algebras, we refer to  \cite{Sm13a} and \cite[Theorem 7.12]{Ba-Sm15} (we do not repeat the technical details for the application of the transfer machinery to non-commutative rings, but we note that $\mathsf c (\mathcal O, \theta) \le 2$ was proved in the mentioned papers).

Roughly speaking, all arithmetic results, presented in Theorems \ref{thm:catenary} and \ref{5.6}, carry over to the respective transfer Krull monoids, but we do not reformulate all details.

\begin{theorem} \label{transfer-main}
Let $H$ be a transfer Krull monoid over $C_4 \oplus C_4 \oplus C_4$. 
\begin{enumerate}
\item $\Delta (H) = [1,5]$.

\item There is some $a^* \in H$ with $\min \mathsf L (a^*)=2$ such that $\mathsf L (aa^*)$ is an interval with maximal elasticity for all $a \in H$ with $\rho \big( \mathsf L (a) \big) = \rho (H)$. Every element $a' \in H$ with this property satisfies $\min \mathsf L (a') \ge 2$.

\item If $\theta \colon H \to \mathcal B (C_4^3)$ is a transfer homomorphism with $\mathsf c (H, \theta) \le 7$, then $\mathsf c (H)=7$.
\end{enumerate}
\end{theorem}

\begin{proof}
Let $G=C_4^3$ and let $\theta:H\to\mathcal B(G)$ be a transfer homomorphism.
By \eqref{transfer-basic}, we have $\mathcal L(H)=\mathcal L(G)$.

1. Since $\mathcal L (H) = \mathcal L (G)$, it follows that  $\Delta(H)=\Delta(G)$, and 
Theorem~\ref{thm:catenary} yields $\max\Delta(G)=5$.
Since $\Delta(G)=[1,\max\Delta(G)]$ by \cite[Theorem 6.1.5]{Ge-Gr-Zh26a}, we obtain $\Delta(H)=[1,5]$.

2. This follows from Theorem \ref{5.6}.

3. Since $\mathcal B(G)$ is cancellative, \eqref{transfer-catenary} yields $7=\mathsf c(G)\le\mathsf c(H)\le\max\{7,\mathsf c(H,\theta)\}$.
If $\mathsf c(H,\theta)\le7$, then $\mathsf c(H)=7$.
\end{proof}

\section*{Declaration of generative AI and AI-assisted technologies}
The authors used a large language model during the preparation of this manuscript
for assistance with mathematical exploration, checking arguments,
organization and language editing. This assistance included developing and drafting parts of the proof in Section~\ref{sec:catenary}. The authors are responsible for
the mathematical statements, proofs, references and final text.

\providecommand{\bysame}{\leavevmode\hbox to3em{\hrulefill}\thinspace}
\providecommand{\MR}{\relax\ifhmode\unskip\space\fi MR }
\providecommand{\MRhref}[2]{%
  \href{http://www.ams.org/mathscinet-getitem?mr=#1}{#2}
}
\providecommand{\href}[2]{#2}

\end{document}